\RequirePackage{fix-cm}
\documentclass[smallextended,envcountsect]{svjour3}

\smartqed  
\usepackage[numbers]{natbib}
\usepackage{graphicx,soul,xcolor}
\usepackage{wrapfig}
\usepackage{amssymb, amsfonts}
\usepackage{draftwatermark}
\usepackage{array,tabularx}
\usepackage{nicematrix}
\usepackage{float}
\usepackage{nicematrix}
\usepackage{epstopdf}
\usepackage{geometry,pdflscape}
\SetWatermarkText{} 
\SetWatermarkScale{3}  
\usepackage{mathtools}

\usepackage[flushleft]{threeparttable}
\usepackage{array}
\usepackage{algorithmic,amsmath}
\usepackage{cases}
\usepackage{graphicx,booktabs,makecell,bm}
\usepackage{subcaption}

\newsavebox{\tablebox}
\usepackage{textcomp}
\usepackage{eucal}
\usepackage{mathrsfs}
\usepackage{array}
\usepackage{comment}
\newcolumntype{P}[1]{>{\centering\arraybackslash}p{#1}}
\newcolumntype{M}[1]{>{\centering\arraybackslash}m{#1}}
\usepackage{multirow,rotating,multicol,adjustbox}
\usepackage{hypernat}
\usepackage{textcomp,enumerate}
\usepackage{tikz}
\usepackage{natbib}
\usepackage{capt-of}
\usetikzlibrary{automata, positioning}
\usepackage{xcolor,soul}
\makeatletter

\newtheorem{assumption}{Assumption}

\newtheorem{ineq}{Key Inequalities :}[section]

\numberwithin{equation}{section} 
\makeatother

\usepackage{tabularx}
 \usepackage{etoolbox}
\makeatletter

\usepackage{hyperref}

\definecolor{cNormal}{rgb}{0.00, 0.00, 0.00}
\definecolor{cStudent}{rgb}{0.84, 0.37, 0.00}
\definecolor{cLogistic}{rgb}{0.00, 0.45, 0.70}
\definecolor{cBound1}{rgb}{0.00, 0.62, 0.45}
\definecolor{cBound2}{rgb}{0.80, 0.47, 0.65}
\iftrue
\iffalse
\newcommand{\comments}[1]{\footnote{\textcolor{blue}{\textit{#1}}}}

\newcommand{\PR}[1]{\textcolor{blue}{#1}}
\newcommand{\VS}[1]{\textcolor{red}{#1}}
\newcommand{\RV}[1]{\textcolor{magenta}{#1}}
\else
\newcommand{\comments}[1]{}

\newcommand{\PR}[1]{#1}
\newcommand{\VS}[1]{#1}
\newcommand{\RV}[1]{#1}
\fi
\begin{document}
\title{Cost-Uncertain Chance-Constrained Markov decision processes under mixture distributions}


\author{Paritosh Roy        \and
        Vikas Vikram Singh  \and Abdel Lisser
}


\institute{Corresponding author : Paritosh Roy \at
              Department of Mathematics, Indian Institute of Technology Delhi, Hauz Khas, New Delhi-110016 \\
              \email{paritoshroy.cob2020@gmail.com}           
           \and
          Vikas Vikram Singh \at
             Department of Mathematics, Indian Institute of Technology Delhi, Hauz Khas, New Delhi-110016 \\
             \email{vikassingh@maths.iitd.ac.in}
             \and 
              Abdel Lisser \at
    Laboratory of Signals and Systems, University Paris-Saclay, CNRS, CentraleSupelec, \\ Bat Breguet, 3 Rue Joliot Curie, Gif-sur-Yvette, 91190, France\\
   \email{abdel.lisser@centralesupelec.fr}
}

\date{Received: date / Accepted: date}

\maketitle

\begin{abstract}
Markov decision processes (MDP) provide a well-established framework for analyzing sequential decision-making problems. Nevertheless, a substantial portion of the existing literature assumes that the underlying model parameters, particularly the running costs and transition probabilities, are precisely known. This assumption may be restrictive in practical applications, where model parameters are typically estimated from historical observations and are therefore subject to uncertainty. To address this issue, we study a discounted MDP with random running costs and known transition probabilities, which is formulated as a chance-constrained MDP (CCMDP). It models the situation where the decision maker is interested in the expected discounted cost that is incurred with a certain level of confidence. Since uncertainties arising in real-world applications may exhibit heterogeneous distributional characteristics under varying environmental and operating conditions, mixture distributions offer a flexible framework for their representation. In particular, we investigate mixtures of elliptical distributions and normal-mean-variance mixture distributions. For each distributional setting, we develop convex approximations and establish upper and lower bounds on the optimal value of the underlying CCMDP. As an application of CCMDP, we consider a fisheries management problem. Furthermore, the effectiveness and computational performance of the proposed approximations are assessed through extensive numerical experiments involving randomly generated instances of the fisheries management problem and the widely recognized Garnet class of benchmark MDPs.
\VS{
\keywords{ Markov decision processes \and Chance constraints \and Convex approximations\and Mixture distributions  \and Fisheries management }
}
\end{abstract}

\section{Introduction}
\VS{
Markov decision process provides a mathematical description of sequential decision-making in an uncertain and dynamic environment. The decision maker is interested in a sequence of decisions that minimizes the overall cost incurred. At each decision epoch, the system is in a particular state, and the decision maker selects an action from the set of feasible actions available in that state. Upon choosing an action, an immediate cost is incurred, and the system transitions to one of its state according to a Markov chain. MDPs with finite states and finite actions always have stationary deterministic optimal policy and it can be computed using linear programming as well as dynamic programming based methods \cite{Putterman, Bertsekas}. Much of research on MDPs assume that the model parameters such as running costs and transition probabilities are exactly known. However, in practice, these parameters are typically estimated from historical data and are therefore subject to uncertainty.}

\VS{ Robust MDPs with discounted cost criterion are considered in the literature where the uncertain parameters belong to a prespecified uncertainty set and the objective is to minimize  expected discounted cost under the worst-case scenario. \RV{ Simultaneous consideration of uncertainty in both the transition probabilities and running costs presents additional modeling and computational challenges. Consequently, different strands of the literature consider uncertainty either of the transition probabilities or the running costs while treating the other component as known.}
Early work on robust MDPs for uncertain transition probabilities considered the uncertainty sets that satisfy certain rectangularity assumptions \cite{nilim2005robust, Iyengar, wiesemann2013robust}. For example,   Nilim and El Ghaoui \cite{nilim2005robust} and  Iyengar \cite{Iyengar} considered $(s,a)$-rectangular uncertainty sets in which all the transitions from each state-action pair $(s,a)$ are independent and Wiesemann et al. \cite{wiesemann2013robust} extended the robust MDP theory to the $s$-rectangular uncertainty sets in which all the transitions from each state $s$ are independent. They use robust dynamic programming-based methods to compute a robust optimal policy.
Recently, Clement et al. \cite{grand2025convex} proposed convex reformulations of robust MDPs for both $(s,a)$-rectangular and $s$-rectangular uncertainty sets. Goyal et al. \cite{goyal2023robust} further extended the theory of robust MDPs by considering a more general uncertainty set that need not satisfy either of the rectangularity assumptions. 
\RV{ While the early works and many subsequent studies considered uncertainty in the transition probabilities, assuming running costs to be known, running costs are also subject to uncertainty due to temporal fluctuations and changes in economic and operational conditions. Conversely, transition probabilities may be treated as known when the underlying transition dynamics are reliably estimated from sufficiently rich historical data or characterized by well-established physical or operational mechanisms.}

\VS{Kardes \cite{kardes2014robust} studied robust constrained MDPs, which incorporate constraints on other multiple expected  discounted costs in addition to the objective function defined by an expected discounted reward, considering interval uncertainty in the running costs associated with the constraints while assuming known transition probabilities.}
Varagapriya et al. \cite{VaragpriyaORL, varagapriya2024c, VaragpriyaEJOR} studied robust constrained MDPs with uncertainty in either running costs or transition probabilities and proposed various convex and bilinear programming formulations for computing an optimal policy.}

\VS{
Despite a rich literature, robust MDPs suffer from over-conservatism, especially when uncertainty is well characterized by data or known probability distributions. In such cases, chance-constrained models are preferable, as they balance cost and reliability, avoiding the overly cautious decisions that arise from guarding against worst-case scenarios that are highly unlikely to occur. \RV{Managing CCMDPs becomes significantly more complex when transition probabilities are uncertain, as this factor alone introduces intricate non-linear uncertainty into the model.  }
 Delage and Mannor \cite{Delage} introduced a CCMDP  which allows the decision-maker to explicitly control the probability of undesirable outcomes, thereby providing a balance between performance and risk. They showed that CCMDP is equivalent to a second-order cone programming (SOCP) problem when the reward vector follows a normal distribution and the transition probabilities are exactly known.  The approximation methods are proposed for CCMDP under uncertain transition probabilities and exactly known rewards.
 The CCMDPs for the case of partially known distributions are studied using the distributionally robust approach in \cite{nguyen2024distributionally}. Varagapriya et al. \cite{Varagpriya2023}  considered a constrained MDP with random cost vectors and known transition probabilities and formulated it as a joint CCMDP. When the cost vectors follow an elliptically symmetric distribution, they proposed two SOCP based approximations which give upper and lower bounds on the optimal value of the joint CCMDP. Varagapriya et al. \cite{varagapriya2025convex} further studied the constrained MDP where they considered two cases: (i) only cost vectors are random,  (ii) cost vectors and transition probabilities together are random. They do not specifically assume any particular distributions. Using standard probability inequalities, they proposed several convex approximations under certain conditions on the mean vectors, covariance matrices and bounds of underlying random vectors. They performed extensive numerical experiments and compared their results with \cite{Varagpriya2023}, which assumes an elliptical distribution. Their findings show that convex approximations tailored to known distributions outperform general approximations when the underlying data indeed follows that distribution. }

\VS{While Varagapriya et al. \cite{varagapriya2025convex} handled the highly complex case of simultaneous randomness in both costs and transition probabilities, their distribution-free bounds can be overly conservative when applied to systems with structurally stable dynamics and random cost following some known distribution. In several applications, such as multi-Unmanned Aerial Systems (UAS) mission planning  (modeled as an MDP)\cite{lee2024multi} and moving-target defense (MTD) in wireless networks (modeled as a single-controller stochastic game)\cite{eldosouky2016single}, the state transitions follow prescribed operational rules, with subsequent states determined by the current configuration and selected actions. \RV{ In multi-UAS mission planning \cite{lee2024multi}, the system state explicitly tracks the locations and remaining prizes of all targets alongside the coordinates, fuel, and accumulated prizes of all UASs. The original model assumes deterministic rewards. However, the actual information value of the mission nodes may not be known a priori, making the rewards uncertain. Incorporating such uncertainty directly turns the model into an MDP with an uncountable number of states, making it complex to solve. To avoid this, a modified setting can be considered by replacing the remaining prizes with binary indicators of whether the nodes have been visited, and removing the accumulated prize from the states. This modification retains the same deterministic transition structure. 
Specifically, when the active UAS selects a node, the state variables update with certainty, thereby modifying that UAS's and mission node's specific metrics and yielding an immediate reward while leaving the inactive fleet members unchanged until control is handed off at the depot. The resulting model is a finite state-action MDP with uncertain immediate rewards and \VS{fixed transition probabilities.}} 
In MTD, a base station's choice of encryption configuration determines the next state with probability one. Yet, the immediate utility remains highly uncertain because the computational and energy overhead of the encryption/decryption process varies dynamically depending on an independent attacker's unpredictable strategy. Unpredictable environmental and systemic conditions directly drive the volatility of operational parameters, causing running costs to fluctuate across distinct regimes. To formally capture this resulting heterogeneous uncertainty, mixture distributions provide a natural and flexible mathematical framework.}

\VS{\RV{Motivated by these applications, we}
study a CCMDP where running costs are random: specifically modeled using mixtures of elliptical distributions and normal mean-variance mixtures while transition probabilities are assumed to be exactly known. By exploiting the specific properties of these distribution classes, we develop convex approximations that provide upper and lower bounds on the optimal cost of the CCMDP, where a sufficiently small gap yields a near-optimal policy.  The convex approximations corresponding to a mixture of elliptical distributions involve quantile functions that standard CVX solvers cannot recognize. Thus, we linearise them using tangent and linear interpolations and construct a sequence of linear programs (LPs) by selecting finitely many tangent and interpolation points. We prove that as the number of these points tends to infinity,  the resulting LPs converge to our proposed convex approximations for mixtures of elliptical distributions.
To illustrate practical relevance, we propose a fisheries management problem that balances ecological sustainability with government expenditure. Because fundamental biological mechanisms such as stock migration, growth, and spawning rates naturally follow predictable ecological rules, the transition dynamics of our model are structurally stable. Therefore, we utilize an ecologically plausible, fixed baseline transition matrix to capture the deterministic shifts between four natural population states: abundant, stable, declining, and endangered.
\VS{We conduct numerical experiments on the fisheries management problem using synthetic data for the cost vector that satisfy certain qualitative properties of the model. To assess the resilience of the fisheries model to environmental deviations, we also perform a sensitivity analysis by introducing small perturbations to the baseline transition probability matrices and examining their impact on the near-optimal policy. Furthermore, we conduct extensive numerical experiments on randomly generated instances from the Garnet class of benchmark MDPs of varying sizes to evaluate the proposed approximations. Finally, we compare our approximations with the general approximations developed in \cite{varagapriya2025convex} using data following a mixture of elliptical distributions. The results demonstrate that our approximations, which are specifically tailored to this distributional class, yield tighter bounds than those obtained using the general approximations in \cite{varagapriya2025convex}.}}

\VS{The structure of the rest of the paper is as follows. Section \ref{CCMDP_model} contains the CCMDP model. We present the CCMDP under mixture of elliptical distribution and normal-mean-variance mixtures in Section \ref{ellp} and Section \ref{NMVM}, respectively. The numerical experiments are presented in Section \ref{Numerical}. We conclude the paper in Section \ref{conclusion}.}

\VS{ \section{The Model}\label{CCMDP_model}
We first recall the definition of a discounted MDP and some preliminary results. Then, we consider an uncertain MDP in which the running costs are defined using random variables and the transition probabilities are known.
We formulate the uncertain MDP  as a CCMDP where the objective is to minimize overall cost that is incurred with at least a given confidence level.
}

\subsection{Markov decision process}
\VS{An MDP is defined by}
 a tuple $\{X, (A(x))_{x\in X} , c, P\}$, where
\begin{itemize}
    \item[(i)] \VS{$X$ denotes a finite state space. 
     \item[(ii)] For each $x \in  X$, $A(x)$  denotes the set of actions available at state $x$, and we assume it to be a finite set.
     \item [(iii)] Let $\mathcal{K} = \{(x,a)| x\in X, a\in A(x)\}$ be the set of all states and actions. Then $c=(c(x, a))_{(x,a)\in \mathcal{K}}$ represents a running cost vector, where $c(x,a)$ is the running cost incurred at state $x$ when action $a$ is being taken. 
     \item[(iv)] $P=(P_{xax'})_{(x,a,x')\in \mathcal{K}\times X}$ represents a transition probability vector
     where $P_{xax'}$ is the transition probability from  state $x$ to state $x'$ when action $a\in A(x)$ is being taken.
     }
\end{itemize}

\VS{ We consider a discrete time MDP with $\beta$ as initial distribution on states, i.e., at time $t=0$, initial state of a stochastic system is $x_0$ with probability $\beta(x_0)$ and    an action $a_0$ is taken from action set $A(x_0)$. As a consequence, a cost $c(x_0, a_0)$ is incurred and system moves to state $x_1$, at time $t=1$, with probability $P_{x_0a_0x_1}$. The same thing repeats at time $t=1$ and the process continues infinitely. To calculate overall cost incurred, we use discounted cost criterion where future costs are discounted by a factor $\alpha\in (0,1)$ called discount factor. In order to calculate the discounted cost, a policy needs to be fixed in the beginning, which represents a complete plan according to which actions are being taken over an infinite horizon.  A policy can be represented as a sequence of decision rules, where a decision rule at time $t$ may depend on history at time $t$, and such a decision rule is called a history-dependent decision rule, and the policy is called a history-dependent policy. A history $h_t$ at time $t$ is defined as $h_t = (x_0,a_0,x_1,a_1,\dots,x_{t-1}, a_{t-1},x_t)$. A history dependent policy $u^h$ can be represented as $u^h=(u_t)_{t=0}^\infty$, where 
  $u_t(h_t)$ denotes a decision rule  at history $h_t$. For each history $h_t$ with final state $x_t$, $u_t(h_t)\in \wp(A(x_t))$; $\wp(B)$ denote the set of probability distributions on a given set $B$. When for each $t$, $u_t$ depends only on current state and time $t$, we call the policy
 Markovian. If there exists a decision rule $u$ such that $u_t=u$ for all $t$ and $u$ depends only on the current state, the policy is called stationary.   With some abuse in notation, a stationary policy $u$ is represented as a vector $u=(u(x))_{x\in X}$, where for each $x\in X$, $u(x)\in \wp(A(x))$. According to a stationary policy $u$ whenever the system is at state $x$, action $a\in A(x)$ is taken with probability $u(x, a)$. We denote the set of all history-dependent strategies by $F^H$.} 

\VS{Consider a vector of stochastic processes $(X_t, A_t)_{t=0}^\infty$, where $X_t$ and $A_t$ denote a state and action at time $t$, respectively. For a given initial distribution $\beta$ and a policy $u^h$, let
$\mathbb{E}_\beta^{u^h}$
denotes the expectation taken over state-action trajectories. The expected discounted cost for a fixed discount factor $\alpha \in (0, 1)$ is defined by 
\begin{equation}\label{exp-disc-cost}
    C_{\alpha}(\beta,u^h)=(1-\alpha)\sum_{t=0}^\infty \alpha^t\mathbb{E}_{\beta}^{u^h}c(X_t, A_t).
\end{equation}
It is well known that there exists a stationary optimal policy which minimizes the expected discounted cost defined by \eqref{exp-disc-cost} \cite{Putterman, Altman}, and it can be obtained from an optimal solution of a linear programming (LP) problem. It uses the fact that the expected discounted cost defined by \eqref{exp-disc-cost} can be written as a weighted sum of the running cost vector $c$ with respect to an occupation measure, and the set of occupation measures corresponding to history-dependent and stationary strategies is the same, and it is equal to the polyhedron given by
\begin{equation}\label{Qeqn}
\mathbf{Q}^{\alpha}(\beta) =
\begin{cases}
\begin{aligned}
&\sum_{x\in X}\sum_{a\in A(x)}\rho(x,a)\left[ \delta_y(x) - \alpha P_{xay} \right] = (1-\alpha)\beta(y),  \ \forall \ y \in X,\\
  &\rho(x,a) \geq 0, \ \forall \  (x,a)\in \mathcal{K},
 \end{aligned}
\end{cases}
\end{equation}
where $\delta_y(x) = 0$ if $y\ne x$, otherwise it takes value 1. 
An optimal policy of MDP can be obtained by solving the following linear programming (LP) problem
\begin{equation} \label{LP}
    \min_{\rho\in \mathbf{Q}^\alpha(\beta)} \sum_{(x,a)\in \mathcal{K}} c(x,a) \rho(x,a).
\end{equation}
If $\rho^*$ is an optimal solution of \eqref{LP}, an optimal policy of the MDP  is defined by 
\begin{align}\label{opt_soln_formula}
u^*(x,a) =\frac{\rho^*(x,a)}{\sum_{b\in A(x)}\rho^*(x,b)},  \ \forall \ x\in X, a\in A(x),
\end{align}
whenever the denominator is nonzero, otherwise we can choose $u^*(x) \in \wp(A(x))$ arbitrarily \cite{Altman}.
\subsection{Chance-constrained MDP }\label{CCP}
The LP formulation \eqref{LP} assumes that the running costs and the transition probabilities are exactly known. However, in real life these parameters are estimated from data and are subject to some error, which might lead to erroneous optimal policies.  In this section, we consider an MDP  where transition probabilities are known and running cost vector is a random vector, which we denote as $\tilde{c}$ defined on a probability space $(\Omega, \mathcal{F}, \mathbb{P})$. For each realization $\omega\in \Omega$, the cost vector $\tilde{c}(\omega)=(\tilde{c}(x,a,\omega))_{(x,a)\in \mathcal{K}}$ represents a real- valued vector which remain fixed for entire horizon. Therefore, for each $\omega$ the expected discounted cost is defined by 
\begin{equation}\label{exp-disc-cost-rand}
    \tilde{C}_{\alpha}(\beta,u^h,\omega)=(1-\alpha)\sum_{t=0}^\infty \alpha^t\mathbb{E}_{\beta}^{u^h}\tilde{c}(X_t, A_t,\omega).
\end{equation}
Consequently, the expected discounted cost  becomes a random variable whose realization is given by \eqref{exp-disc-cost-rand}. To account the randomness in the expected discounted cost with certain risk level, we consider the case where for a given policy, decision maker is interested in the minimum threshold  value such that the random expected discounted cost is below the threshold with at least a given confidence level. Such formulation is called CCMDP and are useful in producing optimal policies that are not overly conservative. The optimal policy of CCMDP can be obtained by solving following  chance constraint program  
\begin{equation}\label{RMDP3}
    \begin{split}
     &   \mathop{\min}_{u^h\in F^H,V} \quad V\\
        & \text{s.t.} \qquad
        \mathbb{P}(\tilde{C}_{\alpha}(\beta,u^h) \leq V) \geq \epsilon,
    \end{split}
\end{equation}
where $\epsilon \in (0, 1)$ represents the confidence level of the decision maker. Since the transition probabilities are exactly known, using equivalence between the set of occupation measures, corresponding to history dependent and stationary strategies, the problem \eqref{RMDP3} can be restricted to the stationary policies without loss of generality \cite{Varagpriya2023}. Further by using the fact that the set of occupation measures are equivalent to the set $\mathbf{Q}^{\alpha}(\beta)$, the problem \eqref{RMDP3} is equivalent to the following linear chance-constrained programming problem
\begin{equation}\label{LinearCCMDP}
    \begin{split}
     &   \mathop{\min}_{\rho,V} \quad V\\
         \text{s.t.} \qquad
       & \mathbb{P}(\rho^\top \tilde{c} \leq V) \geq \epsilon,\\
        &  \rho \in \mathbf{Q}^\alpha(\beta),
    \end{split}
\end{equation}
where $\top$ denotes transposition (for details of equivalence see Proposition 1 of \cite{Varagpriya2023}). Delage and Mannor \cite{Delage} showed that \eqref{LinearCCMDP} is equivalent to an  SOCP problem when the running cost vector $\tilde{c}$ follows a multivariate normal distribution, and the same result can be generalized for multivariate elliptically symmetric distribution \cite{Varagpriya2023}. However, in practice, the heterogeneity of underlying uncertainty sources is more rigorously accommodated by employing mixture distributions. We consider a CCMDP  under mixture of elliptical distributions and normal mean-variance mixture distribution separately. For each case, we show that the equivalent reformulation of \eqref{LinearCCMDP} is not a convex optimization problem and propose convex approximations to compute upper and lower bounds on the optimal value of the original problem.   
}

\VS{
\section{CCMDP under mixture of elliptically symmetric distributions} \label{ellp}
We consider the CCMDP  \eqref{LinearCCMDP} where the running cost vector $\tilde{c}$ follows a mixture of elliptically symmetric distributions. All the distributions which belong to the elliptical family need not posses a density function. In this paper, we only consider those distribution which has a probability density function.  We first give some basic definitions and preliminary results which are used in subsequent analysis.
\begin{definition}
A $d$-dimensional random vector $\xi$ is said to follow elliptically symmetric distribution with a location parameter $\mu$ and a positive definite scale matrix $\Sigma$ if its probability density function is given by
\begin{equation*}
        f(\mathfrak{u})=\frac{a}{\sqrt{\det(\Sigma)}} g\left(\sqrt{(\mathfrak{u}-\mu)^\top \Sigma^{-1} (\mathfrak{u}-\mu)}\right)
    \end{equation*}
    where $\det(\cdot)$ denotes the determinant of a matrix,  $g(\cdot)$ is the radial density and $a >0 $ is the normalization constant. In short, we denote it as $\xi\sim$ Ellip$_d(\mu, \Sigma, g)$. 
\end{definition}
A $d$-dimensional elliptical distribution with location parameter $\mu =\bm{0}$ and scale matrix $\Sigma = I$ is called a spherical distribution \cite{Fang(1990)}, where $\bm{0} $ and $I$ denote the vector of all zeros and the identity matrix, respectively.
\begin{lemma}\label{lemma 1} [Lemma 2.2 of \cite{Henrion}]
  If a random vector $\xi\sim$ \emph{Ellip}$_d(\mu, \Sigma, g)$ , the chance constraint $\mathbb{P}(\xi^\top x \le b)\ge \epsilon$ is equivalent to 
  \[
  \mu^\top x + F^{-1}(\epsilon) ||\Sigma^{1/2}x||\le b,
  \] 
  where $F^{-1}(\cdot)$ denotes the quantile function of one dimensional spherical distribution and  $\Sigma^{1/2}$ denotes  positive definite square root matrix of  $\Sigma$. 
\end{lemma}
\begin{definition}
    A $d$-dimensional random vector $\xi$ is said to follow a mixture of $K$ elliptical distributions Ellip$_d(\mu_i, \Sigma_i, g_i)$, $i=1, 2, \ldots, K$, if there exists a weight vector $\bm{\pi}=(\pi_i)_{i=1}^K$ satisfying $\pi_i\ge 0$, $i=1,2,\ldots, K$ and $\sum_{i=1}^K\pi_i =1$, such that the probability density function $f$ of $\xi$ can be written as
    \[
    f(\mathfrak{u}) = \sum_{i=1}^K \pi_i f_i(\mathfrak{u}), \ \forall \ \mathfrak{u}\in \mathbb{R}^d, 
    \]
    where $f_i$ denotes the probability density function of $i$th elliptical distribution used in the mixture.
\end{definition}
We denote a mixture of $K$ elliptical distributions by M-Ellip$_d(\bm{\mu}, \bm{\Sigma}, \bm{g}, \bm{\pi})$, where $\bm{\mu}=(\mu_i)_{i=1}^K$, $\bm{\Sigma}=(\Sigma_i)_{i=1}^K$,   $\bm{g} = (g_i)_{i=1}^K$.
\begin{theorem}
   Let $\tilde{c} \sim$ M-Ellip$_{|\mathcal{K}|}(\bm{\mu}, \bm{\Sigma}, \bm{g}, \bm{\pi})$. Then, the CCMDP \eqref{LinearCCMDP} is equivalent to the following optimization problem
     \begin{equation}\label{MMDP2}
 \begin{split}
 \mathop{\min}_{\rho,V,\eta}& \quad V \\
 s.t \ \
 & \mu_{i}^\top\rho+ F_i^{-1}(\eta_i)||\Sigma_i^{1/2}\rho||\leq V, \ \forall \ i=1,2,\ldots,K,\\
 &\sum_{i=1}^K \pi_i\eta_i\geq \epsilon, \ \PR{ 0 \leq \eta_i \leq 1, \ \forall \ i=1,2, \ldots, K},\\
 &\rho \in \mathbf{Q}^{\alpha}(\beta).
\end{split}
\end{equation}
where $F_i^{-1}(\cdot)$ is a quantile function of one-dimensional spherical distribution corresponding to $i$th elliptical distribution used in the mixture.
\end{theorem} 
\begin{proof}
Since the probability density function of $\tilde{c}$ is a convex combination of the $K$ different probability density functions, the chance constraint present in \eqref{LinearCCMDP} can be written as 
\begin{equation}\label{mix-CC}
\sum_{i=1}^K \pi_i \mathbb{P}_{\tilde{c}\sim \text{Ellip}_{|\mathcal{K}|}(\mu_i, \Sigma_i, g_i)} (\rho^\top\tilde{c}\le V) \ge \epsilon.
\end{equation}
The constraint \eqref{mix-CC} is equivalent to
\begin{equation}
\left\{
\begin{aligned}\label{mix-equi}
    &\mathbb{P}_{\tilde{c}\sim \text{Ellip}_{|\mathcal{K}|}(\mu_i, \Sigma_i, g_i)} (\rho^\top\tilde{c}\le V) \ge \eta_i,\ \forall \ i=1,2,\ldots, K\\
    &  \sum_{i=1}^K\pi_i\eta_i\geq \epsilon,\\
    & \PR{0 \leq \eta_i \leq 1, \ \forall \ i=1,2,\ldots, K}. 
\end{aligned}
\right.
\end{equation}
By applying Lemma \ref{lemma 1} on the chance constraints present in \eqref{mix-equi}, we get the reformulation \eqref{MMDP2}.
\end{proof}
}

\VS{The reformulation \eqref{MMDP2} of the CCMDP is a non-convex optimization problem, due to term $F_i^{-1}(\eta_i)||\Sigma_i^{1/2}\rho||$, which is difficult to solve using known optimization solvers. We propose two convex approximations whose optimal values give upper and lower bounds on the optimal value of the CCMDP  \eqref{LinearCCMDP}.  
It requires  $F_i^{-1}(\eta_i)$ to satisfy the following assumption.
 \begin{assumption}\label{ASS1}
    For $i=1,2,\dots,K$, the quantile function $F_i^{-1}(\eta_i)$ is a convex function on [0.5,1]. 
\end{assumption}
The second-order derivative of the function   $F_i^{-1}(\eta_i)$ is given by\PR{ $ -\frac{1}{a^2}
\frac{g_i'(F_i^{-1}(\eta_i))}{\big(g_i(F_i^{-1}(\eta_i))\big)^3}$ }and the Assumption \ref{ASS1} can be verified by checking its sign. It is indeed satisfied by certain spherical distributions, e.g., the distributions listed in Table \ref{Tab1} satisfy the Assumption \ref{ASS1}.
\PR{
\begin{table}[H]
\centering
\caption{List of some spherical distributions}
\label{Tab1}
 \begin{tabular}{l   c }
\hline
Probability distribution  & \hfill Radial density function ( $g(\mathfrak{u})$ ) \\
\hline
\\
Standard Normal  &$ e^{\frac{-\mathfrak{u}^2}{2}}$ \\ \\
 Pearson type VII &$ (1+\frac{\mathfrak{u}^2}{r})^{-N};N>\frac{1}{2},r>0$ \\ \\
 t & $ (1+\frac{\mathfrak{u}^2}{m})^{\frac{-(1+m)}{2}}; m>0 \text{ an integer}$\\ \\
 Cauchy & $  (1+\frac{\mathfrak{u}^2}{r})^{-1}; r>0$\\ \\
  Laplace & $  e^{-|\mathfrak{u}|}$\\ \\
  Logistic & $\frac{e^{-u}}{(1+e^{-u})^2}$ \\ \\
\hline
\end{tabular}
\end{table}
}}

\RV{\subsection{Upper bound approximation}
The norm terms $\|\Sigma_i^{1/2} \rho\|_2, i=1,\ldots,K,$ in the CCMDP problem \eqref{MMDP2}, is upper bounded by $\overline{V}_i^* (>0)$ given by $\overline{V}_i^*=\mathop{\max}_{\rho \in \mathbf{Q}^{\alpha}
 (\beta) } \left\{\sum_{j=1}^{|\mathcal{K}|}\rho_j ||(\Sigma_{i}^{1/2})_j||_2\right\}; (\Sigma_{i}^{1/2})_j $  is the $j^{th}$ column of $ (\Sigma_{i}^{1/2}).$ }
 \VS{\begin{theorem}
     Let Assumption \ref{ASS1} holds and $\delta_{1i},\ i=1,\ldots,K$ are small real numbers from $[0,1)$. The optimal value of the following convex optimization problem 
     \begin{equation}\label{CNVX_UP}
 \begin{split}
 \mathop{\min}_{\rho,V,\eta}& \quad V \\
 \text{ s.t.} \ \
  & \mu_{i}^\top\rho+ F_i^{-1}(\eta_i).\overline{V}_i^*\leq V\VS{,} \ \forall \ i=1,2,\ldots,K, \\
 &\sum_{i=1}^K\pi_i\eta_i\geq \epsilon, \\
 & 0.5 \leq \eta_i \leq 1-\delta_{1i}, \ \forall \ i=1,2, \ldots,K,\\
 &\rho \in \mathbf{Q}^{\alpha}(\beta),
 \end{split}
\end{equation}
is an upper bound of the optimal value of CCMDP \eqref{MMDP2}.
 \end{theorem}}
 \begin{proof}
  \RV{ It is enough to show that the feasible region of \eqref{CNVX_UP} is contained in the feasible region of \eqref{MMDP2}. Let $(\rho,V,\eta)$ be a feasible solution of \eqref{CNVX_UP}. 
 Using the definition of $\overline{V_i}^*$ and the fact that $F_i^{-1}(\eta_i) \ge 0$ for $\eta_i \ge 0.5$, we get 
  \[
  \mu_i^\top \rho + F_i^{-1}(\eta_i)\|\Sigma_i^{1/2}\rho\|_2 \le \mu_i^\top \rho + F_i^{-1}(\eta_i)\overline{V_i}^* \le V 
  \]
  Therefore, $(\rho,\eta,V)$ is a feasible solution of \eqref{MMDP2}.}
 \end{proof}
 
\VS{Although \eqref{CNVX_UP} is a convex optimization problem, standard convex solvers (SDPT3, SeDuMi, and MOSEK, etc) cannot solve it directly because they are unable to handle quantile functions that lack an analytical form.  We address this issue by employing a piecewise linear approximation for the quantile functions $F_i^{-1}(\eta_i)$, for all $i=1,\ldots, K,$ by taking finitely many interpolation points from $[0.5, 1-\delta_{1i}]$. For each set of interpolation points, we propose a linear programming problem whose optimal value give upper bound on the optimal value of \eqref{CNVX_UP}. Later we show that for sufficiently large number of interpolation points, the optimal value of the linear programming problem converges to the optimal value of \eqref{CNVX_UP}.  }

\RV{For every $i=1,\ldots,K,$ we take $N_1$ interpolation points $0.5=\eta_{i,1}<\eta_{i,2}<\ldots<\eta_{i,N_1}=1-\delta_{1i}$.
 For each $j=1,2,\ldots, N_1-1$, the linear interpolation polynomial of the function $F_i^{-1}(\eta_i)$ in the interval $[\eta_{i,j}, \eta_{i,j+1}]$ is given by
\begin{align*}
 F_i^{-1}(\eta_{i,j}) + (\eta_i - \eta_{i,j}) \frac{F_i^{-1}(\eta_{i,j+1})-F_i^{-1}(\eta_{i,j})}{\eta_{i,j+1}-\eta_{i,j}}
=a_{ij}+b_{ij}\eta_i,
\end{align*}
where $a_{ij}=\frac{\eta_{i,j+1}.F_i^{-1}(\eta_{i,j})-\eta_{i,j}.F_i^{-1}(\eta_{i,j+1})}{\eta_{i,j+1}-\eta_{i,j}}$ and $b_{ij}= \frac{F_i^{-1}(\eta_{i,j+1})-F_i^{-1}(\eta_{i,j})}{\eta_{i,j+1}-\eta_{i,j}}.$ 
Under Assumption \ref{ASS1}, the function $F_i^{-1}(\eta_i)$  is a convex function  in $[0.5,1-\delta_{1i}]$. Therefore, 
 \begin{equation} \label{quant-eq}
         F_i^{-1}(\eta_i)\le\max_{j=1,2,\dots, N_1-1} 
         \{a_{ij} + b_{ij}\eta_i\}, \ \forall \ \eta_i \in [0.5,1-\delta_{1i}].
 \end{equation}
}
\begin{theorem}
 \VS{\RV{Let Assumption \ref{ASS1} holds}. The optimal value of the following  LP problem}
 \PR{
 \begin{equation}\label{MMDP3}
 \begin{split}
 \mathop{\min}_{\rho,V,\eta,t}& \quad V \\
 \text{ s.t.} \ \
  & \mu_{i}^\top\rho+ t_i.\overline{V}_i^*\leq V\VS{,} \ \forall \ i=1,2,\ldots,K, \\
 &t_i \geq a_{ij}+b_{ij}\eta_i\PR{,} \ \ \forall \ i=1,2,\ldots K,j=1,2,\ldots,N_{1}-1, \\
 &\sum_{i=1}^K\pi_i\eta_i\geq \epsilon, \\
 & 0.5 \leq \eta_i \leq 1-\delta_{1i}, \ \forall \ i=1,2, \ldots,K,\\
 &\rho \in \mathbf{Q}^{\alpha}(\beta),
 \end{split}
\end{equation}
 }
is an upper bound of the optimal value of the problem \eqref{CNVX_UP}.
\end{theorem}
\begin{proof}
Let ($\rho,V,\eta,t$) \VS{be a feasible solution  of \eqref{MMDP3}. It follows from \eqref{quant-eq} that
\begin{equation} \label{quant-eq-2}
    F_i^{-1}(\eta_i) \le t_i, \ \forall \ i=1, 2, \ldots, K.
\end{equation}
Using 
\eqref{quant-eq-2} and the fact that $\overline{V}_i^* >0$, we have 
\[
 \RV{\mu_{i}^\top\rho+ F_i^{-1}(\eta_i). \overline{V}_i^*\le V, \ \forall \ i=1, 2, \ldots, K.}
\]
Thus, ($\rho,V,\eta$) is a feasible solution of \eqref{CNVX_UP}.
}
\end{proof} 
\VS{The LP problem \eqref{MMDP3} depends on number of interpolation points $N_1$. Later we show that for sufficiently large $N_1$ optimal value of \eqref{MMDP3} converges to the optimal value of \eqref{CNVX_UP}. Thus, an upper bound of the optimal value of the CCMDP \eqref{MMDP2} can be obtained by solving \eqref{MMDP3} with  large $N_1$.}

\RV{\VS{To derive a  lower bound convex approximation of the CCMPDP \eqref{MMDP2}, we need following  assumption on the 
mixing weight vector $\bm{\pi}$}
\begin{assumption} \label{ass2}
    The mixing weight vector $\bm{\pi}$ belongs to the set $\mathbf{E}$, given by 
\[
\mathbf{E}=\left\{\bm{\pi} \in \mathbb{R}^K| \sum_{i=1}^K \pi_i=1,\pi_i \ge 2(1-\epsilon),\ \forall \ i=1,\ldots,K\right\}.
\]
\end{assumption}
}
\RV{\begin{remark}
 The set $E$ gets bigger as  $\epsilon \to 1^-$, and the number of distributions $K$ in the mixture distributions, is upper bounded by   $\lfloor \frac{1}{2(1-\epsilon)}\rfloor$.
 \end{remark}
Under Assumption \ref{ass2}, we have the following lemma, which is used to derive the convex approximations.}
\begin{lemma}\label{lemmathm} 
 \RV{\VS{Let Assumption \ref{ass2} holds.} \VS{If a vector $(\eta_i)_{i=1}^K$ satisfies the conditions} $0\leq \eta_i\leq 1$, $i=1,2,\ldots, K$, and $\sum_{j=1}^K\pi_j\eta_j\geq \epsilon$,  then $\eta _i\geq 0.5$ for all $i=1,2,\ldots, K$.}
 \end{lemma}
\begin{proof} 
\VS{The vector $(\eta_i)_{i=1}^K$ satisfy the following inequality}
 \begin{align}\label{lemmaine} 
 \epsilon\le \sum_{j=1}^K\pi_j\eta_j= \sum_{j=1,j\neq i}^K\pi_j\eta_j +\pi_i\eta_i\leq \sum_{j=1,j\neq i}^K\pi_j+\pi_i\eta_i=1-\pi_i(1-\eta_i).
 \end{align}
 \RV{
 Since $\bm{\pi} \in \mathbf{E},$ the inequality \eqref{lemmaine} can be written as 
 \[\epsilon \le 1-2(1-\epsilon)(1-\eta_i),\] which implies $\eta_i \ge 0.5.$}
 \end{proof}
 
\subsection{Lower bound approximation}
\RV{The norm terms $\|\Sigma^{1/2}_i\rho\|_2, i=1,\ldots,K$ in the constraints of the CCMDP problem \eqref{MMDP2} can be bounded below by $\underline{V}_i^* (>0)$ given by $\underline{V}_i^*=\min_{\rho\in Q^{\alpha}(\beta)}\ \|\Sigma^{1/2}_i\rho\|_2.$
\begin{theorem}
 Let Assumption \ref{ASS1} and \ref{ass2} holds.\PR{ Then there exists $(\delta_{21},\delta_{22},\ldots,\delta_{2K}) \in [0,1)^K $ such that $F_i(1-\delta_{2i}) $ is finite for all $i=1,\ldots,K$ and }the optimal value of the following convex optimization problem
\begin{equation}\label{CNV_LB}
 \begin{split}
 \mathop{\min}_{\rho,V,\eta}& \quad V \\
 \text{ s.t.} \ \
  & \mu_{i}^\top\rho+ F_i^{-1}(\eta_i).\underline{V}_i^*\leq V\VS{,} \ \forall \ i=1,2,\ldots,K, \\
 &\sum_{i=1}^K\pi_i\eta_i\geq \epsilon, \\
 & 0.5 \leq \eta_i \leq 1-\delta_{2i}, \ \forall \ i=1,2, \ldots,K,\\
 &\rho \in \mathbf{Q}^{\alpha}(\beta),
 \end{split}
\end{equation}
is a lower bound of the optimal value of the CCMDP \eqref{MMDP2}.
\end{theorem}}
\begin{proof}
   \RV{\VS{It is enough to show that every optimal solution of \eqref{MMDP2} is a feasible point in \eqref{CNV_LB}}. Let $(\rho,\eta,V)$ be an optimal solution of \eqref{MMDP2}.
   Since, Assumption \ref{ass2} holds, so from lemma \ref{lemmathm}, $\eta_i\ge 0.5$ for all $i=1,\ldots,K$ and hence $F_i^{-1}(\eta_i) \ge 0.$ Also, we have $||\Sigma_i^{1/2}\rho||_2 \ge \underline{V}_i^*.$}
\RV{Therefore, 
\begin{align}\mu_i^\top\rho +F_i^{-1}(\eta_i) \underline{V}_i^* \le \mu_i^\top\rho +F_i^{-1}(\eta_i)||\Sigma_i^{1/2}\rho||_2 \le V. \label{mid-eqn}
\end{align}
Further, from \ref{mid-eqn}, we get $\eta_i \le F_i\Bigg(\frac{V- \min\limits_{\rho' \in \mathbf{Q}^{\alpha}(\beta)}\mu_i \rho'}{ \underline{V}_i}\Bigg)$ for all $i$. These upper bounds on $\eta_i$s are independent of any particular optimal solution of \eqref{MMDP2}. For each $i$, we therefore choose $\delta_{2i} \in [0,1)$ such that the corresponding upper bound is equal to $ 1-\delta_{2i}$. Hence, $(\rho,\eta,V)$ is a feasible solution of \eqref{CNV_LB}.
}

\end{proof}
\RV{
  Now similar to the problem \eqref{CNVX_UP}, the problem \eqref{CNV_LB} involves the quantile functions $F_i^{-1}(\eta_i),i=1,\ldots, K$, therefore, despite of being a convex problem, it can not be solved by the standard convex optimization solvers. In this case, we use a tangent approximation of the quantile functions $F_i^{-1}(\eta_i),i=1,\ldots, K$ to address this issue.}

\VS{
We consider the functions $F_i^{-1}(\eta_i)$, $i=1,2,\ldots, K$ and find its tangent approximation on $[0.5,1-\delta_{2i}]$ by taking $N_2$ tangent points $\eta_{i,j},j=1, 2,\ldots, N_{2}$ from $[0.5,1-\delta_{2i}]$ such that $0.5=\eta_{i,1}<\eta_{i,2}<...<\eta_{i,N_{2}}=1-\delta_{2i}$. The first order Taylor series approximation of the function $F_i^{-1}(\eta_i)$ around the point $\eta_{i,j}$ is given by 
\[
F_i^{-1}(\eta_{i,j})+(F_i^{-1})'(\eta_{i,j}) (\eta_i-\eta_{i,j})=c_{ij}+d_{ij}\eta_i,
\]
where  $c_{ij}= F_i^{-1}(\eta_{i,j})-\eta_{i,j}.(F_i^{-1})'(\eta_{i,j})$, $d_{ij}= (F_i^{-1})'(\eta_{i,j})$. The derivative of quantile function $F_i^{-1}(\eta_i)$ in terms of density function is given by $(F_i^{-1})'(\eta_{i,j})=\frac{1}{f_i\left(F_i^{-1}(\eta_{i,j})\right)}.$ Since $F_i^{-1}(\eta_i)$ is a convex function in $[0.5,1-\delta_{2i}]$, we have
\begin{equation}\label{quant-eq-3}
    F_i^{-1}(\eta_i)\ge \max_{j=1, 2,\ldots, N_2}\{c_{ij}+d_{ij}\eta_i\}, \ \forall \ \eta_i\in [0.5,1-\delta_{2i}].
\end{equation}} 
\begin{theorem}
\VS{ \RV{Let Assumption \ref{ASS1}, \ref{ass2} hold}. The optimal value of the following  LP problem  }
\RV{\begin{equation}\label{MMDP4}
\begin{split}
 \mathop{\min}_{\rho,V,\eta, t} & \ V \\
s.t. \ &\ \mu_i^\top \rho+t_i.\underline{V}_i^* \leq V,\ i=1,2,\ldots,K,  \\
&t_{i}\geq c_{ij}+d_{ij}\eta_i ,\ j=0,1,2,\ldots,N_{2},\ i=1,2,\ldots,K,  \\
&\sum_{i=1}^K\pi_i\eta_i \geq \epsilon,\ 
0.5 \le \eta_i \le 1-\delta_{2i}, \  \forall \ i=1,2,\ldots,K,\\
& \rho \in \mathbf{Q}^{\alpha}(\beta), 
\end{split}
\end{equation}
\PR{where $c_{i0}=d_{i0}=0 \ ,\ i=1,2,\ldots,K$, 
is a lower bound for the optimal value of  \eqref{CNV_LB}.}}
\end{theorem}
\begin{proof} 
\VS{ It is enough to show that for every feasible solution of \eqref{CNV_LB} there exists a feasible solution of \eqref{MMDP4}.
Let $(\rho,V,\eta)$ be a feasible solution of  \eqref{CNV_LB}. 
Define,
\begin{equation}\label{cov-1}
t_i= \max_{j=1, 2,\ldots, N_2}\{c_{ij}+d_{ij}\eta_i\}, \ \forall \ i=1, 2,\ldots, K.
\end{equation}
\RV{Then, we can write 
 \begin{align*}
 V&\geq \mu_{i}^\top \rho+ F_i^{-1}(\eta_i).\underline{V}_i^* \\
 &\ge\mu_i^\top\rho+\max_{j=1, 2,\ldots, N_2}\{c_{ij}+d_{ij}\eta_i\}.\underline{V}_i^*\\
 &= \mu_i^\top \rho+t_i.\underline{V}_i^*.
 \end{align*}
 The first inequality follows because $(\rho, V,\eta)$ is a feasible solution of  \eqref{CNV_LB}. The second inequality \VS{and third equality follows from \eqref{quant-eq-3} and \eqref{cov-1}, respectively. Therefore, $(\rho,V,\eta,t)$ is a feasible solution of  \eqref{MMDP4}.
}
}
} 
 
    \end{proof}
\VS{In the next section, we show that for sufficiently large $N_2$, the optimal value of \eqref{MMDP4} converges to the optimal value of \eqref{CNV_LB}. Thus, the lower bound on the optimal value of \eqref{MMDP2} can be obtained by solving \eqref{MMDP4} with large $N_2$.}

\RV{\subsection{Asymptotic convergence of the linear programming approximations}
The final upper and lower bound LP approximations of the CCMDP \eqref{MMDP2} are given by the optimization problems \eqref{MMDP3},\eqref{MMDP4}, respectively, whose optimal values depend on the choice of \PR{the interpolation points in  $[0.5,1-\delta_{1i}] \text{ and tangent points in } [0.5,1-\delta_{2i}], \text{ for }\ i=1,\ldots,K.$} It is worth noting that regardless of these choices, the optimal values of \eqref{MMDP3} and \eqref{MMDP4} provide valid upper and lower bounds, respectively, on the optimal values of the convex optimization problems \eqref{CNVX_UP} and \eqref{CNV_LB}.}

\RV{
\VS{As the number of interpolation and tangent points increases indefinitely through systematic refinements of the previous partition, we show that the optimal value of LPs \eqref{MMDP3} and \eqref{MMDP4} converge to the optimal values of \eqref{CNVX_UP} and \eqref{CNV_LB}, respectively.
 Since these refinements yield sequence of LPs with common objective function, the convergence analysis primarily focuses on the limiting behavior of their feasible sets. }
\VS{To study this, we recall the notion of Painlevé–Kuratowski convergence of sets \cite{rockafellar1998variational}, a standard concept in variational analysis of optimization problems.}  It provides a natural framework for examining the convergence of the feasible sets of the sequence of LPs. Suppose $(X,d)$ is a metric space. If $\{B_n\}_{n \in \mathbb{N}}$ is a sequence of sets where $B_n \subseteq X$, then we have the following definitions 
\[
\overline{lim}_{n \to \infty} B_n =\{x \in X\ |\ \exists \ \{x_{n_k}\}_{k \in \mathbb{N}} \subseteq X \ such \ that \ x_{n_k} \in B_{n_k} \ and \ x_{n_k} \to x\},
\]
\[\underline{lim}_{n \to \infty} B_n =\{ x \in X \ |\ \exists \{x_n\}\subseteq X\ \text{ such   that}\  x_n \in B_n \text{ for all but finitely many } n\text{ and } x_n \to x  \}\]
 and if $\overline{lim}_{n \to \infty} B_n=\underline{lim}_{n \to \infty} B_n =lim_{n \to \infty} B_n,$ then the sequence converges.
}
\\
\subsubsection{Convergence of upper bound LPs}\label{ULP_convergence}
\RV{The LP \eqref{MMDP3} is an upper bound approximation of \eqref{MMDP2}. \PR{For each $i=1,\ldots,K$,} we initially take $N_1$ interpolation points and denote the corresponding feasible set as $\mathcal{F}_1.$ \PR{We do the simultaneous partition of all the $K$ intervals and denote the $n^{th}$ partition for the $i^{th}$ interval obtained by refinement as $\mathcal{P}_{n}^i$}. Let $\mathcal{F}_n$ be the feasible sets of the LP \eqref{MMDP3} corresponding to $\mathcal{P}_n^i.$ We take the refinements in such a way that $||\mathcal{P}_n^i||:=$ the largest length of the sub intervals in the partition $\mathcal{P}_n^i$, converges to zero as $n \to \infty$. It is easy to check that $\mathcal{F}_n \subseteq \mathcal{F}_{n+1}$. With this property, following from  section \textbf{B} of \cite{rockafellar1998variational}, we have $lim_{n \to \infty}\mathcal{F}_n= \overline{\cup_{n \in \mathbb{N}}\mathcal{F}_n}$;  $\overline{B}$ \VS{denotes} the closure of \VS{a given} set $B.$ Consider an optimization problem, 
\begin{equation}\label{Lim_cnv_up}
 \begin{split}
 \mathop{\min}_{\rho,V,\eta,t}& \quad V \\
 \text{ s.t.} \ \
  & \mu_{i}^\top\rho+t_i.\overline{V}_i^*\leq V\VS{,} \ \forall \ i=1,2,\ldots,K, \\
  & t_i \ge F_i^{-1}(\eta_i), \forall \ i=1,2,\ldots,K, \\
 &\sum_{i=1}^K\pi_i\eta_i\geq \epsilon, \\
 & 0.5 \leq \eta_i \leq 1-\delta_{1i}, \ \forall \ i=1,2, \ldots,K,\\
 &\rho \in \mathbf{Q}^{\alpha}(\beta).
 \end{split}
\end{equation}
\VS{Let $\mathcal{F}$} denotes the feasible region of \eqref{Lim_cnv_up} \VS{which} is equivalent to  \eqref{CNVX_UP}.
\begin{lemma}
    The sequence $\mathcal{F}_n$ converges to $\mathcal{F}$ as $n \to \infty.$
\end{lemma}}
\begin{proof}
   \RV{ Since, for any feasible point $(\overline{\rho},\overline{V},\overline{\eta},\overline{t})$ of \eqref{MMDP3} with $n^{th}$ partition, we have $\ \overline{t}_i \ge \max\limits_{j=1,\ldots,|\mathcal{P}_n^i|-1}\{a_{ij}+b_{ij} \overline{\eta_i}\} \ge F_i^{-1}(\overline{\eta}_i), \text{ for all } i=1,\ldots,K.$ This implies for any $n$, $\mathcal{F}_n \subseteq \mathcal{F}.$ Also, by definition  $(\mathcal{F}_n)_{n\in \mathbb{N}}$ and $\mathcal{F},$  are closed sets, therefore,  $lim_{n \to \infty}\mathcal{F}_n= \overline{\cup_{n \in \mathbb{N}}\mathcal{F}_n} \subseteq \mathcal{F}.$}

   \RV{
    Now, let $(\rho,V,\eta,t)\in \mathcal{F},$ and we construct the sequence $\{\eta^n\}$ where $\eta_i^n=\eta_i\text{, if }\eta_i=1-\delta_{1i};\ \eta_i +\frac{1}{(n+1)^m} \text{, if $\eta_i <1-\delta_{1i}$ where $ m$ is a large number such that $\eta_i+\frac{1}{(n+1)^m} \le 1-\delta_{1i}$}\text{ for all } i \text{ and } n.$ Therefore, $\eta^n \to \eta$ as $n \to \infty.$ We write $\max\limits_{j=1,\ldots,|\mathcal{P}_n^i|-1}\{a_{ij}+b_{ij}\zeta_i\}=H_n^i(\zeta_i)$. 
    \PR{ We can bound the global approximation error as 
    \[\sup_{\zeta_i \in [0.5,1-\delta_{1i}]} |H_n^i(\zeta_i)-F_i^{-1}(\zeta_i)| \le \sup_{\substack{\zeta_i,\zeta_i'\in [0.5,1-\delta_{1i}], \\|\zeta_i-\zeta'_i| \le ||\mathcal{P}_n^i||}} |F_i^{-1}(\zeta_i)-F_i^{-1}(\zeta_i')|.\]} Since $F_i^{-1}$ is uniformly continuous on the compact interval $[0.5,1-\delta_{1i}],$  $H_n^i$ converges uniformy to $ F_i^{-1} $ as $ ||\mathcal{P}_n^i|| \to 0$ when $n \to \infty.$  }

\RV{Now, using the triangle inequality we get 
\begin{align}\label{H_n_conv}
\Big|H_n^i(\eta_i^n)- F_i^{-1}(\eta_i)\Big| &\le \Big|H_n^i(\eta_i^n)- F_i^{-1}(\eta_i^n)\Big|+\Big| F_i^{-1}(\eta_i^n)-F_i^{-1}(\eta_i)\Big|\\
&\to 0.\nonumber
\end{align}
The first part of the RHS tends to zero as $H_n^i$ uniformly converges $F_i^{-1}$ on $[0.5,1-\delta_{1i}]$ for all $i$, and the second part converges to $0$ as $ F_i^{-1} $ is continuous on $[0.5,1-\delta_{1i}]$ and $\eta_i^n \to \eta_i$ as $n\to \infty$. Therefore, for each $i=1,\ldots,K$, we can write 
\begin{align}\label{helpeqn}
H_n^i(\eta_i^n)= F_i^{-1}(\eta_i) +r^n_i,\ \forall\ n.
\end{align} where the sequence $\{r_i^n\},$ defined by $r_i^n:=H_n^i(\eta_i^n)- F_i^{-1}(\eta_i),$ satisfies $r_i^n \to 0$ as $n \to \infty.$}
   \RV{ We further consider the sequences $\{\rho^n\},\ \{t^n\},\ \{V^n\}$, where $\rho^n=\rho,\ t^n_i=t_i+r^n_i,$ and $V^n= V+\max\limits_{i=1,\ldots,K} \overline{V}_i^*r_i^n \ \text{ for all }i \ \&\ n .$ Naturally, the sequence $(\rho^n,V^n,\eta^n,t^n) \text{ converges to } (\rho,V,\eta,t)$; also using \eqref{helpeqn}, the definitions of $\rho^n,V^n,\eta^n,t^n$ and the property $t_i \ge F_i^{-1}(\eta_i)$, we can easily show that $(\rho^n, V^n, \eta^n, t^n) \in \mathcal{F}_n.$ Therefore, $(\rho,V,\eta,t) \in \underline{lim}_{n \to \infty}\mathcal{F}_n=lim_{n \to \infty} \mathcal{F}_n.$ This implies $\mathcal{F} \subseteq lim_{n \to \infty} \mathcal{F}_n$. Therefore, $lim_{n \to \infty} \mathcal{F}_n=\mathcal{F}.$}
 
\end{proof}

\RV{ Now, we look into the convergence of the sequence of the optimal values, given by $\{V^n\}$.
\begin{theorem}\label{valseqn_con_up}
    The sequence $\{V^n\}_{n \in \mathbb{N}}$, where $V^n$ is the optimal value of the LP \eqref{MMDP3} with feasible region $\mathcal{F}_n$ converges to the optimal value of the problem \eqref{Lim_cnv_up}.
\end{theorem}}
\begin{proof}
    \RV{  Let $(\rho^n,V^n,\eta^n,t^n) \in \mathcal{F}_n$ be the optimal solution of the $n^{th}$ problem. Then, we can get the common bound on the solution as follows
   \begin{align}
   L=\min_{i=1}^K\min_{\rho \in Q^{\alpha}(\beta)}\mu_i^\top\rho \le\  & V^n \ \le V^1
   \le  \max_{i=1}^K\Big[\max_{\rho \in Q^{\alpha}(\beta)}\mu_i^\top\rho + \max_{j=1,\ldots,N_1-1}\{a_{ij}+b_{ij} \}\overline{V}_i^* \Big]=M (say), \forall\ n\\
   0 \le & t_i^n \le \frac{M-L}{\min\limits_{i=1,\ldots,K} \overline{V}_i^*}, \forall\ i,\forall \ n,\\
   0 \le & \eta_i^n \le 1, \forall \ i,\forall \ n,\\
   0\le & \rho^n(x,a) \le 1 \ \text{ for all } x,a \text{ and } n. 
   \end{align} Since the bounds are independent of $n$,  the sequence of optimal solutions $\big\{(\rho^n,V^n,\eta^n,t^n)\big\} \subseteq \mathfrak{C},$ \VS{where $\mathfrak{C}$} is the compact orthotope defined by the bounds. Therefore, there exists a subsequence $\big\{(\rho^{n_l},V^{n_l},\eta^{n_l},t^{n_l})\big\}_{l \in \mathbb{N}}$ such that $(\rho^{n_l},V^{n_l},\eta^{n_l},t^{n_l}) \to (\rho^*,V^*,\eta^*,t^*) \in \mathfrak{C}$ as $l \to \infty.$ This implies $(\rho^*,V^*,\eta^*,t^*) \in \overline{lim}_{n \to \infty} \mathcal{F}_n =\mathcal{F}.$ }

   \RV{Let $(\bar{\rho},\bar{V},\bar{\eta},\bar{t})$ be any point in $\mathcal{F}=\underline{lim}_{n \to \infty}\mathcal{F}_n$. Therefore, there exists $(\bar{\rho}^n,\bar{V}^n,\bar{\eta}^n,\bar{t}^n) \in \mathcal{F}_n$ for all $n$ but finitely many such that $(\bar{\rho}^n,\bar{V}^n,\bar{\eta}^n,\bar{t}^n) \to (\bar{\rho},\bar{V},\bar{\eta},\bar{t}) \text{ as } n \to \infty.$ Now, for sufficiently large $N_c \in \mathbb{N}$, $(\bar{\rho}^{n_l},\bar{V}^{n_l},\bar{\eta}^{n_l},\bar{t}^{n_l}) \in \mathcal{F}_{n_l}$ for all $l\ge N_c.$ Since $V^{n_l}$ is optimal in $\mathcal{F}_{n_l}$, therefore, 
    \[
   V^{n_l} \le  \bar{V}^{n_l} \text{ which implies }
   V^* \le  \bar{V} \text{ as } l \to \infty.
   \] Therefore, $V^*$ is optimal value of \eqref{Lim_cnv_up} and $(\rho^*,V^*,\eta^*,t^*)$ is the optimal solution. }

   \RV{ We have shown that the subsequence $\big\{(\rho^{n_l},V^{n_l},\eta^{n_l},t^{n_l})\big\}$ converges to the optimal solution of \eqref{Lim_cnv_up}, and further it is true that any subsequence of the sequence $\big\{V^{n}\big\}$ also converges to $V^*$. If not then suppose there exists a subsequence $\big\{V^{n_k}\big\} \not \to V^*$ as $k \to \infty.$ Since $\mathcal{F}_{n_k} \subseteq \mathcal{F}_{n_{k+1}} \subseteq \mathcal{F}$, $ V^* \le V^{n_{k+1}} \le V^{n_k} \text{ for all } k. $ So, $lim_{k \to \infty} V^{n_k}> V^*.$ But $\big\{(\rho^{n_k},V^{n_k},\eta^{n_k},t^{n_k}) \big\} \subseteq \mathfrak{C}$, so from the same arguments as the above, it has a subsequence that converges to an optimal solution $(\rho', V^*,\eta',t') \in \mathcal{F}$. So, $V^{n_k}$ has a subsequence that converges to $V^*$ contradicting the condition that $lim_{n \to \infty} V^{n_k}> V^*$. Therefore, $lim_{n \to \infty} V^n=V^*.$}

\end{proof}

\subsubsection{Convergence of lower bound LPs} 
\RV{In this case, we take $ N_2$ tangent points initially and increase the number of tangent points and further proceed with the partitions in the same way as in \ref{ULP_convergence}. \VS{Let $\mathcal{P}_n^{'i}$ be the $n^{th}$ partition and define $\mathfrak{L}_n^i(\zeta_i):=\max\limits_{j=1,\ldots,|\mathcal{P}_n^{'i}|}\{c_{ij}+d_{ij}\zeta_i\}$ for $\zeta_i \in [0.5,1-\delta_{2i}].$ } Then, $\mathfrak{L}_n^i(\zeta_i )\le \mathfrak{L}_{n+1}^i(\zeta_i)\le F^{-1}_i(\zeta_i)  \text{ for all } n .$  \PR{Furthermore, we can bound the global error as
\[  \sup_{\zeta_i \in [0.5,1-\delta_{2i}]}|F_i^{-1}(\zeta_i)- \mathfrak{L}_n^i(\zeta_i) |\le \sup_{\substack{\zeta_i,\zeta_i'\in [0.5,1-\delta_{2i}], \\|\zeta_i-\zeta'_i| \le ||\mathcal{P}_n^{'i}||}}|F_i^{-1}(\zeta_i)-F_i^{-1}(\zeta_i')|. \]
 Since $F_i^{-1}$ is uniformly continuous on the compact interval $[0.5,1-\delta_{2i}]$,} it follows that $\mathfrak{L}_n^i$ converges uniformly to $F_i^{-1}$ as $||\mathcal{P}_n^{'i}|| \to 0$ when $n \to \infty$. We denote the feasible region coming from \eqref{MMDP4} associated with $n^{th}$ partition as $\mathcal{D}_n$, and it is easy to verify that $\mathcal{D}_{n}$ is closed, and $\mathcal{D}_{n+1} \subseteq \mathcal{D}_{n} \ \text{for all } n.$ Therefore, from section \textbf{B} of \cite{rockafellar1998variational}, we can get $lim _{n \to \infty} \mathcal{D}_n=\cap_{n=1}^{\infty}\mathcal{D}_n.$} 

\RV{  Let us consider the optimization problem equivalent to \eqref{CNV_LB} as 
\begin{equation}\label{Lim_CNV_LB}
 \begin{split}
 \mathop{\min}_{\rho,V,\eta}& \quad V \\
 \text{ s.t.} \ \
  & \mu_{i}^\top\rho+t_i.\underline{V}_i^*\leq V\VS{,} \ \forall \ i=1,2,\ldots,K, \\
  & t_i \ge F_i^{-1}(\eta_i),\forall \ i=1,2,\ldots,K,\\
 &\sum_{i=1}^K\pi_i\eta_i\geq \epsilon, \\
 & 0.5 \leq \eta_i \leq 1-\delta_{2i}, \ \forall \ i=1,2, \ldots,K,\\
 &\rho \in \mathbf{Q}^{\alpha}(\beta).
 \end{split}
\end{equation} We denote its feasible region as $\mathcal{D}.$ Note that $\mathcal{D}\subseteq\mathcal{D}_n$,  for all $n.$}
\RV{\begin{lemma}
    The sequence of feasible regions $\mathcal{D}_n$ converges to $\mathcal{D}$ as $n \to \infty.$
\end{lemma}}
\begin{proof}
   \RV{ Since  $\mathcal{D} \subseteq \mathcal{D}_n $ for all $n,$ we have $ \mathcal{D} \subseteq \cap_{n=1}^{\infty}\mathcal{D}_n=lim_{n \to \infty} \mathcal{D}_n.$
Now, let $(\rho,V, \eta,t) \in lim_{n \to \infty}\mathcal{D}_n$. So, there exists a sequence $\Big\{(\rho^n,V^n,\eta^n, t^n)\Big\}_{n \in \mathbb{N}} $ such that $(\rho^n,V^n,\eta^n, t^n) \in \mathcal{D}_n$ for all $n$ except finitely many  and   $(\rho^n,V^n,\eta^n, t^n) \to (\rho,V, \eta,t)$ as $n \to \infty$. Therefore, for sufficiently large $n$, we have
\begin{align}
&\mu_i^\top\rho+t_i^n\underline{V}_i^* \le V^n \label{ineq_1}\\
&t_i^n \ge \max_{j=1,\ldots, |\mathcal{P}_n^{'i}|}\{c_{ij}+d_{ij} \eta_i^n\}=\mathfrak{L}_n^i(\eta_i^n)\label{ineq-2}\\
& \sum_{i=1}^K \pi_i \eta_i^n \ge \epsilon \label{ineq-3}\\
&\rho^n \in \mathbf{Q}^{\alpha}(\beta)\label{ineq-4}
\end{align}
Now, using similar arguments as \eqref{H_n_conv} we can get $\mathfrak{L}_n^i(\eta^n_i) \to  F_i^{-1}(\eta_i)$ as $n \to \infty.$
Therefore, taking $n \to\infty$ in the above inequalities \eqref{ineq_1},\eqref{ineq-2},\eqref{ineq-3},\eqref{ineq-4}, we can get $(\rho, V, \eta , t) \in \mathcal{D} .$}
\RV{Therefore, $lim_{n \to \infty} \mathcal{D}_n= \mathcal{D}.$}
\end{proof}
\RV{\begin{theorem}
    The sequence $\big\{V^n\big\}_{n \in \mathbb{N}}$, where $V^n$ is the optimal value of the LP \eqref{MMDP4} with the feasible region $\mathcal{D}_n$, converges to the optimal value of the problem \eqref{Lim_CNV_LB}.
\end{theorem}}
\begin{proof}
\RV{If $(\rho^n,V^n,\eta^n,t^n) \in \mathcal{D}_n$ is optimal solution of the LP associated with $\mathcal{D}_n.$ Then, we can derive finite bounds on the solution as 
\begin{align}
L \le\ V^n \le& \max_{i=1,\ldots,K}\{\max_{\rho \in Q^{\alpha}(\beta)}\mu_i^\top \rho\ +\ F_i^{-1}(\epsilon)\underline{V}_i^* \}=M_1(say),\ \forall \ n, \\
0\le t^n_i\le& \frac{M_1-L}{\min_{i=1,\ldots,K} \underline{V}_i^*}\ \forall \ i,\ \forall\ n,\\
0.5\le \eta_i^n\le& 1,\ \forall \ i,\ \forall \ n,\\
0 \le \rho^n(x,a)\le &1,\ \forall \ x,\ a,\ n.
\end{align}
These bounds are finite and independent of $n$. Therefore, the sequence of optimal solutions lies inside the compact orthotope generated by these bounds. The rest of the proof can be completed with similar arguments as in Theorem \ref{valseqn_con_up}.}    
\end{proof}

\subsection{Bounds on gap }\label{gapsection}
\PR{
We define the gap between the upper and lower bound approximations of the CCMDP as 
\begin{equation}\label{per-gap} 
\text{Gap}(\%) = \frac{\text{UB}-\text{LB}}{\text{LB}} \times 100,
\end{equation}
where UB and LB denote the optimal \VS{values} of the upper and lower bound approximations, respectively. This gap serves as a measure of the approximation quality, with a smaller Gap(\%) indicating a better quality approximation. Additionally, a theoretical bound on the gap can be expressed as 
\begin{align} \label{THGAP}
\text{G}_c = \frac{\text{U}_c-\text{L}_c }{\text{L}_c}\times 100,
\end{align}
where U$_c$ and L$_c$ are \VS{upper and lower} bounds on UB and LB, respectively. Clearly, the Gap(\%) lies in $[0,\text{G}_c]$.
}

\PR{
At the optimality of the upper bound approximation problem \eqref{MMDP3}, we have 
\begin{align}
V=\max \limits_{i=1, 2,\ldots, K}\{\mu_i^\top \rho+ t_i \overline{V}_i^*\}. \label{TGeqn1}
\end{align} 
Consider $\mathcal{G}=\big\{ i\ : \ V=\mu_i^\top \rho+ t_i \overline{V}_i^*\big\}$. Then, there must exists $\bar{i}\in \mathcal{G}$ such that \begin{align}
t_{\bar{i}} = \max_{j=1, 2, \ldots, N_1-1} \{a_{\bar{i}j} + b_{\bar{i}j}\eta_{\bar{i}}\}. \label{TGeqn2}
\end{align}
Otherwise, we have \(t_{i} > \max_{j=1, 2,\ldots, N_1-1} \{a_{ij} + b_{ij}\eta_i\} \textbf{ for all }  i \in \mathcal{G}. \) 
Define
\begin{gather*}
\quad \ t_i' = \max_{j=1, 2, \ldots, N_1-1} \{a_{ij} + b_{ij}\eta_i\}, \ \forall \ i=1,2,\ldots, K, \\
 V'=\max \limits_{i=1,2,\ldots, K}\{\mu_i^\top \rho+ t_i' \overline{V}_i^*\}.
\end{gather*} 
Clearly, $t_i \ge t_{i}'$ for all $i=1,\ldots,K$, and the inequality is strict for all $i \in \mathcal{G}.$
Using this inequality and the definition of $\mathcal{G}$, we can write as follows,
\begin{gather*}
\ V=\mu_i^\top \rho+ t_i \overline{V}_i^* >\mu_i^\top \rho+ t_i' \overline{V}_i^*, \ \forall \ i \in \mathcal{G},\\
 \ V>\mu_i^\top \rho+ t_i \overline{V}_i^* \ge\mu_i^\top \rho+ t_i'\overline{ V}_i^* ,\ \forall \ i \in \mathcal{G}^c . 
\end{gather*}
This implies $V' < V$, and also it is easy to check $(\rho,V',\eta, t')$ is a feasible solution of \eqref{MMDP3}.  This contradicts the fact that \(V\) is the optimal value of \eqref{MMDP3}.}
\PR{
Therefore, combining \ref{TGeqn1}, \ref{TGeqn2}, and the fact that all \(\eta_i \in [0,1]\), we obtain  
\begin{align}
V\le \ \max_{i=1,\dots,K}\Big\{ \max_{\rho \in \mathbf{Q}^\alpha(\beta)} \mu_i^\top \rho \Big\} \ +\ \max\limits_{\substack{{i=1,\ldots,K, }\\ {j=1,\ldots,N_1-1}}} \{a_{ij} + b_{ij}\}\cdot \max_{i=1,\ldots,K} \overline{V}_i^* \label{TGeqn3}.
\end{align}
Furthermore, at the optimality of the lower-bound approximation problem \eqref{MMDP4}, we also have  
\begin{align}
\RV{V= \max_{i=1,\ldots,K} \Big\{\mu_i^\top \rho \ +\ t_i \underline{V}_i^* \Big\}},
\end{align}}

\PR{
\RV{
which leads to the inequality  
\begin{align}
V\geq \ \max_{i=1\ldots,K} \min_{\rho \in \mathbf{Q}^{\alpha}(\beta)} \mu_i^\top \rho. \label{TGeqn4}
\end{align}  }
Hence, the right-hand sides of \ref{TGeqn3} and \ref{TGeqn4} establish the extremal bounds, denoted by \(\text{U}_c\) and \(\text{L}_c\), respectively.  
}

\section{CCMDP under normal mean-variance mixture distribution} \label{NMVM}
\VS{In this section, we consider CCMDP  \eqref{LinearCCMDP} where the cost vector $\tilde{c}$ follow a normal mean-variance mixture (NMVM) distribution. We propose SOCP-based approximations which give upper and lower bounds on the optimal value of \eqref{LinearCCMDP}. 
\begin{definition}\label{defNMVM} 
 An $n$-dimensional random vector $\xi$ is said to follow an NMVM distribution, denoted by $\xi \sim$NMVM$_n(\mu,\gamma,\Sigma, W)$, if it has the following representation $\xi\stackrel{d}{=} \mu+ \gamma W+\sqrt{W}\Sigma^{1/2}Z$,
where 
\begin{enumerate}
\item $\stackrel{d}{=}$ represents that the random vectors on both sides have the same distribution,
\item $Z$ follows an $n$-dimensional standard normal distribution,
\item $W$ is a positive random variable and is independent of $Z$, 
\item \PR{$\Sigma \in \mathbb{R}^{n \times n }$} is a positive definite matrix and $\Sigma^{1/2}$ denotes  positive definite square root matrix of  $\Sigma$,
\item $\mu \text{ and } \gamma $ are $n$-dimensional real vectors.
\end{enumerate}
\end{definition}
}
\VS{
\begin{theorem}\label{Thm2.2}
     Let the cost vector $\tilde{c}\sim \text{NMVM}_{|\mathcal{K}|}(\mu,\gamma,\Sigma, W)$.
     The CCMDP \eqref{LinearCCMDP} is equivalent to the following problem
\begin{subequations}\label{OMDP}
\begin{align}
\mathop {\min}_{\rho,V}& \ V \nonumber \\
\text{s.t.} \ &
\mathbb{E}_W\left[\Phi\left(\frac{-\gamma^\top \rho\sqrt{W}}{||\Sigma^{1/2}\rho||_2} + \frac{V-\mu^\top \rho}{\sqrt{W}||\Sigma^{1/2}\rho||_2}\right)\right] \geq \epsilon, \label{OMDP1}\\
 &\rho \in \mathbf{Q}^\alpha(\beta),
 \end{align}
\end{subequations}
where $\Phi$ is the cumulative distribution function of one-dimensional standard normal distribution and $\mathbb{E}_W(\cdot)$ denotes an expectation operator corresponding to the distribution of $W$.
\end{theorem}
\begin{proof} Let $(\rho, V)$ be a feasible solution of \eqref{LinearCCMDP} and consider a Borel measurable function $f(x) = x^\top \rho$. Since $\tilde{c}\stackrel{d}{=} \mu+ \gamma W+\sqrt{W}\Sigma^{1/2}Z$, for a Borel set $f^{-1}(-\infty, V]$, we can write 
\begin{equation}\label{eq1-bet}
\mathbb{P}\left\{ \tilde{c} \in f^{-1}(-\infty , V)\right\}=\mathbb{P}\left\{\mu + \gamma W+\sqrt{W}\Sigma^{1/2}Z \in f^{-1}(-\infty ,V)\right\}.
\end{equation}
It follows from \eqref{eq1-bet} that the chance constraint present in \eqref{LinearCCMDP} is feasible if and only if 
\begin{equation}\label{eq2-bet}
\mathbb{P}\left\{\frac{Z^\top \Sigma^{1/2}\rho}{||\Sigma^{1/2}\rho||_2}\leq\frac{-\gamma^\top \rho\sqrt{W}}{||\Sigma^{1/2}\rho||_2} + \frac{V-\mu^\top \rho}{\sqrt{W}||\Sigma^{1/2}\rho||_2}\right\} \geq \epsilon.
\end{equation}
Since $\frac{Z^\top \Sigma^{1/2}\rho}{||\Sigma^{1/2}\rho||_2}$ follows a one-dimensional standard normal distribution, and $Z$ and $W$ are independent, \eqref{eq2-bet} is therefore equivalent to \eqref{OMDP1}.
\end{proof}
 The optimization problem \eqref{OMDP} is not easy to handle directly due to the presence of the expected value constraint. To construct SOCP-based approximations whose optimal values give upper and lower bounds on the optimal value of  \eqref{OMDP}, we assume the random variable $W$ to have bounded support.
}
\PR{
\begin{assumption}\label{ASSMW}
 The positive random variable $W$ has bounded support that is $W \in [w_l,w_u]$ for some $w_l,w_u  > 0.$      
\end{assumption} \RV{Notably, Assumption \ref{ASSMW} characterizes a non-heavy-tailed subclass of NMVM distributions, restricting the support of the underlying random mixing factor $W$ to a bounded interval while retaining the flexibility of normal mean-variance mixtures to capture complex and heterogeneous environments. Consequently, such a formulation is suitable for environments where extreme realizations are relatively unlikely and, conditional on the prevailing mixing condition, the uncertainty follows a Gaussian distribution. Note that this formulation reduces to a finite mixture of normal distributions when the random mixing factor $W$ is discrete and has finite support.}}

\VS{We list few key inequalities which are frequently used to prove the subsequent results in the paper.
\begin{ineq}
\vspace{-1ex}
\leavevmode
 \begin{enumerate}
\item $-\gamma^{\top} \rho \geq -||\gamma||_2||\rho||_2$.
\item $-\gamma^\top  \rho \leq ||\gamma||_2||\rho||_2$.
\item $\sqrt{w_l} \leq \sqrt{ W} \leq \sqrt{w_u}$.
\item $||\Sigma^{1/2}\rho||_2\geq\sqrt{\lambda_{min}}||\rho||_2$;
$\lambda_{min} $ is the minimum eigen value of the positive definite matrix $\Sigma$.
\end{enumerate}
\end{ineq}
\RV{ The inequalities 1 and 2 directly come from the standard Cauchy-Schwarz inequality. Inequality 3 follows directly from the Assumption \ref{ASSMW}, and inequality 4 can be derived easily from the positive definiteness of $\Sigma$ and its orthogonally diagonalizable property.}
}
\PR{
\begin{theorem}[Upper bound approximation]\label{LBNMVMTHM}
 \PR{Let $\epsilon \ge 0.5$ and Assumption \ref{ASSMW} holds.} Then, the optimal value of the following SOCP problem 
 \begin{equation}\label{eqn12}
\begin{split}
\mathop{\min}_{\rho,V} &\ V\\
s.t.\ & (\rho,V)  \in \mathcal{S}_1,\\
&\rho \in \mathbf{Q}^\alpha(\beta), 
\end{split}
\end{equation}
where 
\begin{equation*}
\mathcal{S}_1= \left\{
\begin{aligned}
          & (w_u \gamma +\mu)^\top \rho + \sqrt{w_u}\ \Phi^{-1}(\epsilon)\|\Sigma^{1/2}\rho\|_2 \le V, \text{ if } \ \gamma \geq \bm{0}, \\
           & (\sqrt{w_lw_u} \gamma + \mu )^\top \rho  +  \sqrt{w_u}\ \Phi^{-1}(\epsilon)\|\Sigma^{1/2}\rho\|_2 \le V, V\ge \mu^\top\rho, \text{ if } \gamma \le \bm{0},\\
            &  \mu^\top \rho+||\gamma||_2||\rho||_2 w_u+\Phi^{-1}(\epsilon)\sqrt{w_u}||\Sigma^{1/2}\rho||_2 \le V, \text{ if } \gamma \text{ contains entries }\\
              &\hfill \text{of both sign,}\nonumber
    \end{aligned}          
      \right.
    \end{equation*}
 is an upper bound on the optimal value of \eqref{OMDP}. Here, $\bm{0}$ denotes the zero vector and the inequalities $(\gamma \le \bm{0}, \gamma \ge \bm{0})$  are component-wise.
\end{theorem}
}
\begin{proof}
\PR{It is enough to show that a feasible solution of \eqref{eqn12} is a feasible solution of \eqref{OMDP} for every choice of $\gamma$. 
Let $(\rho,V)$ be a feasible solution of \eqref{eqn12}. This implies that}
\PR{
\begin{equation}\label{eq3-bet}
\left\{
\begin{aligned}
    &\Phi \left(\frac{-\gamma^\top \rho\sqrt{w_u}}{||\Sigma^{1/2}\rho||_2} + \frac{V-\mu^\top \rho}{\sqrt{w_u}||\Sigma^{1/2}\rho||_2}\right) \ge \epsilon,\ \text{ if } \gamma \ge \bm{0}\\
    &\Phi \left(\frac{-\gamma^\top \rho\sqrt{w_l}}{||\Sigma^{1/2}\rho||_2} + \frac{V-\mu^\top \rho}{\sqrt{w_u}||\Sigma^{1/2}\rho||_2}\right) \ge \epsilon, V \ge\mu^\top \rho,\ \text{ if } \gamma \le \bm{0}\\
   & \Phi\left( \frac{-||\gamma||_2\sqrt{w_u}||\rho||_2}{||\Sigma^{1/2}\rho||_2}+\frac{V-\mu^\top \rho}{\sqrt{w_u}||\Sigma^{1/2}\rho||_2}\right)\geq \epsilon\ \text{ if } \gamma \text{ has entries of both sign.}
    \end{aligned}
    \right.
\end{equation}
}

\PR{Using the key inequalities 1,3, and the fact that for every choice of $\gamma$, $V\ge \mu^\top \rho $, we have}
\PR{
\begin{equation*}
\left\{
    \begin{aligned}
        & \frac{-\gamma^\top \rho\sqrt{W}}{||\Sigma^{1/2}\rho||_2} + \frac{V-\mu^\top \rho}{\sqrt{W}||\Sigma^{1/2}\rho||_2} \ge \frac{-\gamma^\top \rho\sqrt{w_u}}{||\Sigma^{1/2}\rho||_2} + \frac{V-\mu^\top \rho}{\sqrt{w_u}||\Sigma^{1/2}\rho||_2}, \ \text{ if } \gamma \ge \bm{0}\\
        &\frac{-\gamma^\top \rho\sqrt{W}}{||\Sigma^{1/2}\rho||_2} + \frac{V-\mu^\top \rho}{\sqrt{W}||\Sigma^{1/2}\rho||_2} \ge
        \frac{-\gamma^\top \rho\sqrt{w_l}}{||\Sigma^{1/2}\rho||_2} + \frac{V-\mu^\top \rho}{\sqrt{w_u}||\Sigma^{1/2}\rho||_2}, \ \text{ if } \gamma \le \bm{0}\\
        &\frac{-\gamma^\top \rho\sqrt{W}}{||\Sigma^{1/2}\rho||_2} + \frac{V-\mu^\top \rho}{\sqrt{W}||\Sigma^{1/2}\rho||_2} \ge
        \frac{-\sqrt{w_u}||\gamma||_2||\rho||_2}{||\Sigma^{1/2}\rho||_2}+\frac{V-\mu^\top \rho}{\sqrt{w_u}||\Sigma^{1/2}\rho||_2},\ \text{ if } \gamma \text{ has }\\
       & \text{entries of both sign.}
    \end{aligned}
    \right.
\end{equation*}}
\PR{
Since $\Phi(\cdot)$ is an increasing function, using \eqref{eq3-bet} we get 
\[
\Phi\left(\frac{-\gamma^\top \rho\sqrt{W}}{||\Sigma^{1/2}\rho||_2} + \frac{V-\mu^\top \rho}{\sqrt{W}||\Sigma^{1/2}\rho||_2}\right)\geq \epsilon.
\]
This implies that \eqref{OMDP1} is satisfied.
Therefore, $(\rho,V)$ is a feasible solution of  \eqref{OMDP}.
}
\end{proof}
\VS{
To derive lower bound approximation of \eqref{OMDP}, we need the following lemma. 
\begin{lemma}\label{LMb1}   
Let Assumption \ref{ASSMW} holds and  $\epsilon  \ge \Phi \left(\frac{||\gamma||_2\sqrt{w_u}}{\sqrt{\lambda_{min}}}\right)$. If $(\rho,V )$ is a feasible solution of the problem \eqref{OMDP}, then $V\geq \mu^\top \rho$.
\end{lemma}
\begin{proof}
Using the key inequalities 2, 3, and 4, we have 
\[
\frac{-\gamma^\top \rho\sqrt{W}}{||\Sigma^{1/2}\rho||_2} \leq \frac{||\gamma||_2\sqrt{w_u}}{\sqrt{\lambda_{min}}},
\]
which in turn implies that 
\begin{equation} \label{bet-eq4}
\Phi\left(\frac{-\gamma^\top \rho\sqrt{W}}{||\Sigma^{1/2}\rho||_2} +\frac{V-\mu^\top \rho}{\sqrt{W}||\Sigma^{1/2}\rho||_2}\right)\leq \Phi\left(\frac{||\gamma||_2\sqrt{w_u}}{\sqrt{\lambda_{min}}}+\frac{V-\mu^\top \rho}{\sqrt{W}||\Sigma^{1/2}\rho||_2}\right).
\end{equation}
Using \eqref{OMDP1} and \eqref{bet-eq4}, we get
\[
\mathbb{E}_W\left[\Phi\left(\frac{||\gamma||_2\sqrt{w_u}}{\sqrt{\lambda_{min}}}+\frac{V-\mu^\top \rho}{\sqrt{W}||\Sigma^{1/2}\rho||_2}\right)\right]\geq \epsilon \ge \Phi\left(\frac{||\gamma||_2\sqrt{w_u}}{\sqrt{\lambda_{min}}}\right). 
\]
Since, $\Phi$ is an increasing function, $V\geq \mu^\top \rho$.
\end{proof}
We propose an SOCP problem whose optimal value gives a lower bound on the optimal value of  \eqref{OMDP}.
}
\PR{
\begin{theorem}[Lower bound approximation] \label{UBNMVMTHM}
Let Assumption \ref{ASSMW} holds and  $\epsilon  \ge \Phi \left(\frac{||\gamma||_2\sqrt{w_u}}{\sqrt{\lambda_{min}}}\right)$.
Then, the optimal value of the following SOCP problem
\begin{subequations}\label{lob}
\begin{align}
\mathop{\min}_{\rho,V} & \ \  V \nonumber\\
\text{s.t.} \ & (\rho,V) \in \mathcal{S}_2,\\
& \rho \in \mathbf{Q}^\alpha(\beta).
\end{align}
\end{subequations}
where 
\begin{equation*}
\mathcal{S}_2=\left\{
\begin{aligned}
           &(w_l \gamma +\mu)^\top \rho + \sqrt{w_l}\ \Phi^{-1}(\epsilon)\|\Sigma^{1/2}\rho\|_2 \le V, \text{ if } \ \gamma \geq \bm{0}, \\
           & (\sqrt{w_l w_u} \gamma + \mu )^\top \rho  +  \sqrt{w_l}\ \Phi^{-1}(\epsilon)\|\Sigma^{1/2}\rho\|_2 \le V, \text{ if } \gamma \le \bm{0},\\
            &\mu^\top \rho+\left(\Phi^{-1}(\epsilon)\sqrt{w_l.\lambda_{min}}-||\gamma||_2\sqrt{w_u.w_l}\right)||\rho||_2\leq V,\text{ if } \gamma \text{ has}\\
              & \text{ entries of both sign,}\nonumber
    \end{aligned}
    \right.
    \end{equation*}
is a lower bound on the optimal value of \eqref{OMDP}.
\end{theorem}
}
\begin{proof} 
\PR{It is enough to show that a feasible solution of \eqref{OMDP} is also a feasible solution of \eqref{lob}. 
Let $(\rho, V)$ be a feasible solution of  \eqref{OMDP}. Then, there exists $\tilde{w}\in [w_l, w_u]$ such that
\begin{equation}\label{eq5-bet}
\Phi\left(\frac{-\gamma^\top \rho\sqrt{\tilde{w}}}{||\Sigma^{1/2}\rho||_2} + \frac{V-\mu^\top \rho}{\sqrt{\tilde{w}}||\Sigma^{1/2}\rho||_2}\right) \geq \epsilon. 
\end{equation}
Using Lemma  \ref{LMb1}, the key inequalities 2 ,3 and 4,  and \eqref{eq5-bet}, and the fact that $\Phi(\cdot)$ is non decreasing function, we have
\begin{equation*}
\left\{
\begin{aligned}
     &\Phi\left(\frac{-\gamma^\top \rho\sqrt{w_l}}{||\Sigma^{1/2}\rho||_2} + \frac{V-\mu^\top \rho} {\sqrt{w_l}||\Sigma^{1/2}\rho||_2}\right) \ge  \Phi \left(\frac{-\gamma^\top \rho\sqrt{\tilde{w}}}{||\Sigma^{1/2}\rho||_2} + \frac{V-\mu^\top \rho}{\sqrt{\tilde{w}}||\Sigma^{1/2}\rho||_2}\right) \ge
     \epsilon,\\&\ \text{ if } \gamma \ge \bm{0}, \\
     &  \Phi \left(\frac{-\gamma^\top \rho\sqrt{w_u}}{||\Sigma^{1/2}\rho||_2} + \frac{V-\mu^\top \rho}{\sqrt{w_l}||\Sigma^{1/2}\rho||_2}\right) \ge\Phi \left(\frac{-\gamma^\top \rho\sqrt{\VS{\tilde{w}}}}{||\Sigma^{1/2}\rho||_2} + \frac{V-\mu^\top \rho}{\sqrt{\tilde{w}}||\Sigma^{1/2}\rho||_2}\right) \ge \epsilon,\\
     &\ \text{ if } \gamma \le \bm{0},\\
    &\Phi\left(\frac{||\gamma||_2.||\rho||_2\sqrt{w_u}}{\sqrt{\lambda_{min}}||\rho||_2}+\frac{V-\mu^\top \rho}{\sqrt{w_l}\sqrt{\lambda_{min}}||\rho||_2}\right)\geq \Phi \left(\frac{-\gamma^\top \rho\sqrt{\tilde{w}}}{||\Sigma^{1/2}\rho||_2} + \frac{V-\mu^\top \rho}{\sqrt{\tilde{w}}||\Sigma^{1/2}\rho||_2}\right) \ge \epsilon,\\ \ &\text{ if } \gamma 
    \text{ has}
    \text{ entries of both signs.}
\end{aligned}
\right.
\end{equation*}
This implies $(\rho,V) \in \mathcal{S}_2$ and hence is a feasible solution of \eqref{lob}.}
\end{proof}

\subsection{Bounds on Gap} 
\VS{ We present extremal bounds on the optimal values of \eqref{eqn12} and \eqref{lob} similar to the ones given in Section \ref{gapsection} for the case of mixture of elliptical distributions. The bounds are summarized in Table \ref{NMVMtable}. }
\begin{table}[ht]
    \centering
     \caption{Extremal bounds for \eqref{eqn12} and \eqref{lob}}
    \label{NMVMtable}
    \begin{tabular}{c|c|c}
   \hline
    UB & $\gamma$& U$_c$\\
    \hline
    & & \\
      &$ \gamma \ge \bm{0}$& $ \max\limits_{\rho \in \mathbf{Q}^\alpha(\beta)}\bigg\{(w_u \gamma +\mu)^\top \rho + \sqrt{w_u}\ \Phi^{-1}(\epsilon)\sum\limits_{i=1}^{ |\mathcal{K}| } \|(\Sigma^{1/2})_i\|_2 \rho_i \bigg\}$; $(\Sigma^{1/2})_i$ is \\
      &&\\
      &&the $i^{th}$ column of the matrix $\Sigma^{1/2}.$\\
      \cline{2-3}
      &&\\
       \eqref{eqn12}  &$\gamma \le \bm{0}$ & $\max \limits_{\rho \in \mathbf{Q}^\alpha(\beta)}\bigg\{(\sqrt{w_l w_u} \gamma + \mu )^\top \rho  +  \sqrt{w_u}\ \Phi^{-1}(\epsilon)\sum\limits_{i=1}^{ |\mathcal{K}| } \|(\Sigma^{1/2})_i\|_2 \rho_i\bigg\}$\\
       &&\\
       \cline{2-3}
       &&\\
       &$\gamma$ contains entries & $\max\limits_{\rho \in \mathbf{Q}^\alpha(\beta)}\bigg\{\mu^\top \rho + \sqrt{w_u}\Phi^{-1}(\epsilon) \sum\limits_{i=1}^{ |\mathcal{K}| } \|(\Sigma^{1/2})_i\|_2 \rho_i\bigg\} + ||\gamma||_2w_u$\\
       & of both signs&\\
       \hline
   \end{tabular}
    \\ [0.5 cm]
   \begin{tabular}{c|c|c}
   \hline
    LB & $\gamma$& L$_c$\\
    \hline
    & & \\
      &$ \gamma \ge \bm{0}$& $ \min\limits_{\rho \in \mathbf{Q}^\alpha(\beta)}\bigg\{(w_l \gamma +\mu)^\top \rho \bigg\}+ \frac{\sqrt{w_l}\ \Phi^{-1}(\epsilon)\sqrt{\lambda_{min}}}{\sqrt{|\mathcal{K}|}}$ \\
      &&\\
      \cline{2-3}
      &&\\
       \eqref{lob}  &$\gamma \le \bm{0}$ & $\min \limits_{\rho \in \mathbf{Q}^\alpha(\beta)}\bigg\{(\sqrt{w_l w_u} \gamma + \mu )^\top \rho  \bigg\} +  \frac{\sqrt{w_l}\ \Phi^{-1}(\epsilon)\sqrt{\lambda_{min}}}{\sqrt{|\mathcal{K}|}} $\\
       &&\\
       \cline{2-3}
       &&\\
       &$\gamma$ contains entries & $\mathop{\min}\limits_{\rho \in \mathbf{Q}^\alpha(\beta)}\mu^\top  \rho\ + \frac {\left(\Phi^{-1}(\epsilon)\sqrt{w_l.\lambda_{min}}-||\gamma||_2\sqrt{w_u.w_l}\right)}{\sqrt{|\mathcal{K}|}}$\\
       & of both signs&\\
       \hline
   \end{tabular}
\end{table}

\PR{Under certain conditions, we derive another lower bound approximation of \eqref{OMDP}, which we later demonstrate, through numerical experiments, to be more efficient than \eqref{lob} in certain cases. To derive a new lower bound approximation, we need the following lemma.
}

 \VS{
 \begin{lemma}\label{lm3}
     Let Assumption \ref{ASSMW} hold. If $(\rho,V)$ is a feasible solution of \eqref{OMDP}, for all $w\in [w_l,w_u]$
     \[
     \mathbb{E}_W\left[\Phi \left(\frac{\sqrt{w}}{\sqrt{W}} g(\rho,V,w) + \frac{||\gamma||_2(w_u-w_l)}{\sqrt{\lambda_{min} }\sqrt{w_l}} \right)\right] \geq \epsilon,
     \]
  where  $g(\rho,V,w)=\frac{-\gamma^\top \rho\sqrt{w}}{||\Sigma^{1/2} \rho||_2} + \frac{V-\mu^\top \rho}{\sqrt{w}\ ||\Sigma^{1/2} \rho||_2}$.
 \end{lemma}
 \begin{proof}
    From the definition of function $g(\rho, V,w)$, we can write 
     \begin{equation}\label{bet-eq6}  
     g(\rho,V,W)=\frac{\sqrt{w}}{\sqrt{W}} g(\rho,V,w) + \frac{\rho^\top  \gamma \ (w-W)}{||\Sigma^{1/2} \rho||_2 \ \sqrt{W}}.
     \end{equation}
Since $\rho^\top  \gamma \ (w-W) \le |\rho^\top  \gamma \ (w-W)| \le ||\rho||_2 ||\gamma||_2 (w_u-w_l)$, using \eqref{bet-eq6}  and key inequalities 3 and 4, we can write
\begin{equation}\label{bet-eq7}
g(\rho,V,W) \le \frac{\sqrt{w}}{\sqrt{W}} g(\rho,V,w) + \frac{||\gamma||_2(w_u-w_l)}{\sqrt{\lambda_{min}} \sqrt{w_l}}.
\end{equation}
 Since $(\rho, V)$ is a feasible solution   of \eqref{OMDP}, it follows from \eqref{bet-eq7} that
 \[
\mathbb{E}_W\left[\Phi\left(\frac{ \sqrt{w}}{ \sqrt{W}} g( \rho,V,w) + \frac{||\gamma||_2(w_u-w_l)}{ \sqrt{ \lambda_{min}} \sqrt{w_l}} \right)\right] \ge  \epsilon.
 \]
 \end{proof}
 }
   
\begin{theorem}\label{lbthm2}
      Let $\epsilon > \Phi\Big(\frac{\|\gamma\|_2(w_u-w_l)}{\sqrt{\lambda_{min}}\sqrt{w_l}}\Big)$.
For each $w\in [w_l, w_u]$, the optimal value of the following SOCP problem    \begin{equation}\label{lb2}
    \begin{aligned}
    \mathop{\min}_{\rho,V}&\quad V\\
    s.t. \ & \rho^\top \gamma \  w - V+\rho^\top \mu + K \sqrt{w} ||\Sigma^{1/2} \rho||_2 \leq 0,\\
     &\rho \in \mathbf{Q}^\alpha(\beta),
     \end{aligned}
     \end{equation}
     where $ K =\frac{\sqrt{w_l}}{\sqrt{w_u}}\Big(\Phi^{-1}(\epsilon)- \frac{\|\gamma\|_2(w_u-w_l)}{\sqrt{\lambda_{min}}\sqrt{w_l}}\Big) >0,$
    is a lower bound of the optimal value for the problem \eqref{OMDP}.
 \end{theorem}
\begin{proof} 
\VS{
Let $(\rho, V)$ be a feasible solution of \eqref{OMDP} and  $w \in [w_l,w_u]$. From  
 Lemma \ref{lm3}, we have 
 \begin{equation}\label{bet-eq8}
 \mathbb{E}_W\left[\Phi \left(\frac{\sqrt{w}}{\sqrt{W}} g(\rho,V,w) + \frac{||\gamma||_2(w_u-w_l)}{\sqrt{\lambda_{min} }\sqrt{w_l}} \right)\right] \geq \epsilon.
 \end{equation}
 Since $\Phi(\cdot)$ is a non-decreasing function, it follows from \eqref{bet-eq8} that $g(\rho,V,w)\ge~0$. Again using the non-decreasing property of $\Phi(\cdot)$ and \eqref{bet-eq8}, we get
 \begin{align*}
 \Phi\left( \frac{\sqrt{w_u}}{\sqrt{w_l}}g(\rho,V,w)+ \frac{||\gamma||_2(w_u-w_l)}{\sqrt{\lambda_{min} }\sqrt{w_l}}\right) &\geq \mathbb{E}_W\left[\Phi \left(\frac{\sqrt{w}}{\sqrt{W}} g(\rho,V,w) + \frac{||\gamma||_2(w_u-w_l)}{\sqrt{\lambda_{min} }\sqrt{w_l}} \right)\right] \\
 &\geq \epsilon.
 \end{align*}
 This implies that
 \[
 \rho^\top \gamma \ w - V+\rho^\top \mu + K \sqrt{w} \ ||\Sigma^{1/2} \rho||_2 \leq 0.
 \]
 }
\end{proof}
 
\VS{Since for each $w\in [w_l,w_u]$}
 the optimal value of the problem \eqref{lb2} gives a lower bound for the optimal value of the problem $\eqref{OMDP}$, \VS{ a more tighter} lower-bound can be obtained by solving the following optimization problem 
\VS{
\begin{align}\label{eqnr1}
\mathop{\max}_{w\in[w_l,w_u]}\mathop{\min}_{\rho\in \mathbf{Q}^\alpha(\beta)}\rho ^\top  \mu+  \rho ^\top  \gamma w  +K\sqrt{w}||\Sigma^{1/2} \rho||_2.
\end{align}
Using $||\Sigma^{1/2}\rho||_2=\ \ \mathop{\max}_{||s||_2\le 1} \ \rho ^\top  \Sigma^{1/2}s$, the optimization problem \eqref{eqnr1} can be further  reformulated as 
\begin{align}\label{r2lb} \mathop{\max}_{w\in[w_l,w_u]}\mathop{\min}_{\rho\in \mathbf{Q}^\alpha(\beta)}\mathop{\max}_{||s||_2\le 1}\quad\rho^\top(\gamma w+\mu+K\sqrt{w}\Sigma^{1/2}s).
\end{align}
For a fixed $w\in [w_l, w_u]$, the objective function of \eqref{r2lb} is a bilinear function of $(\rho, s)$. Since the respective domains are convex and compact sets, we can interchange $\min$ and $\max$ in \eqref{r2lb} using standard minimax theorem. Thus, \eqref{r2lb} is equivalent to  \begin{align}\label{r3eqn} \mathop{\max}_{w\in[w_l,w_u], ||s||_2\le 1}\mathop{\min}_{\rho\in \mathbf{Q}^\alpha(\beta)}\quad\rho^\top(\gamma w+\mu+K\sqrt{w}\Sigma^{1/2}s).
\end{align}
For a fixed $w$ and $s$, the inner minimization problem in \eqref{r3eqn} is a linear programming problem whose dual can be written as
\begin{align*}
 &       \mathop{\max}_{\zeta}\hspace{0.5 em} -(1-\alpha) \ \beta^\top \zeta \\
 \text{s.t.}\  &  (\mu + \gamma w) + K\sqrt{w} \Sigma^{1/2}s +B\zeta \geq \bm{0},
\end{align*}
where the inequalities are taken component-wise and $B=\left(B_{(x,a),y}\right)$ is a $|\mathcal{K}| \times |X|$ order matrix defined as $B_{(x,a),y}= \delta_y(x)-\alpha P_{xay}$.
Therefore, using strong duality of linear programming problem, the optimization problem \eqref{r3eqn} is equivalent to 
\begin{equation}\label{rlb2}
    \begin{split}
        \mathop{\max}_{w,s,\zeta}&\quad -(1-\alpha)\ \beta^\top \zeta \\
        \text{ s.t.} \
         \ &\mu + \gamma w + K\sqrt{w} \Sigma^{1/2}s +B\zeta \geq \bm{0},\\
         &||s||_2 \leq 1, \\
         & w_l \leq w \leq w_u.
    \end{split}
\end{equation}
Thus, the optimal value of \eqref{rlb2} gives a lower bound on the optimal value of \eqref{OMDP}. However, \eqref{rlb2} is not a convex optimization problem due to the presence of the term $ K\sqrt{w} \Sigma^{1/2}s.$ We construct a convex optimization problem whose optimal value gives a lower bound on the optimal value of \eqref{rlb2}, which will also be a lower bound of \eqref{OMDP}.\RV{ To obtain the approximation, we need the following assumption}.}
\VS{
\begin{assumption}\label{ass-par}
All the entries of $\Sigma^{1/2}$ are non-negative.
\end{assumption}
\RV{Aassumption \ref{ass-par} is particularly suitable for uncertain environments that can be modeled using NMVM distributions, where running cost components are influenced by common sources of uncertainty that have consistent effects across different components of the running cost vector.}
\begin{theorem}\label{ALTBDTHM}
\PR{ Let Assumptions \ref{ASSMW} and \ref{ass-par} hold, $\epsilon > \Phi\Big(\frac{\|\gamma\|_2(w_u-w_l)}{\sqrt{\lambda_{min}}\sqrt{w_l}}\Big)$ and  $\delta$ is a very small positive real number}. Then,   the optimal value of the SOCP problem \eqref{TAthm} is a lower bound of the optimal value of \eqref{OMDP}.
     \begin{equation}\label{TAthm}
         \begin{split}
\mathop{\max}_{s, \zeta,\vartheta,\eta}&\quad -(1-\alpha)\ \beta^\top \zeta\\
             s.t. \
            &\PR{(\eta,\vartheta,\zeta) \in \mathcal{L},}\\
            &\RV{ \eta_j \leq\sqrt{s_j.\vartheta_j}, \ j \in \mathcal{K},}\\
            & \|s\|_2 \leq 1, \\
             &w_l s \leq \vartheta \leq w_u s,\\
             & s \ge \delta,
         \end{split}
     \end{equation}
     \PR{where
     \begin{equation*}
     \mathcal{L}=\left\{
         \begin{aligned}
            &\mu+w_l \gamma +K\Sigma^{1/2}\eta  + B \zeta \geq \bm{0}, \ \text{ if } \gamma \ge \bm{0},\\
            &\mu+ w_u \gamma+K\Sigma^{1/2}\eta  + B \zeta \geq \bm{0}, \text{ if } \gamma \le \bm{0},\\
            &\mu+\gamma_{min} w_u \mathbf{1}+K\Sigma^{1/2}\eta  + B \zeta \geq \bm{0}, \text{ otherwise,}
         \end{aligned}
         \right.
     \end{equation*} with $\gamma_{min}$ being the minimum entry of the vector $\gamma$ and $\mathbf{1}$ is the vector with all entries 1.}
 \end{theorem}
 }
 \begin{proof}
 \VS{
\RV{Let $(s,\zeta,\vartheta,\eta)$ be a feasible solution of \eqref{TAthm}.
Define $w =\max_{j\in \mathcal{K}} \left\{ \frac{\vartheta_j}{s_j}\right\}$ and it satisfies $w\in [w_l, w_u]$. Therefore, from the second constraint of \eqref{TAthm}, we get
\begin{equation} \label{ine2}
\sqrt{w} s_j \ge \sqrt{s_j.\vartheta_j} \ge \eta_j, \ \forall \ j\in \mathcal{K}.
\end{equation}}
Using \eqref{ine2} and first constraint of \eqref{TAthm}, we get
}
\PR{
\begin{equation*}
\left\{
\begin{aligned}
       &\mu + \gamma w + K\Sigma^{1/2}\sqrt{w}s + B \zeta \geq
\mu+w_l \gamma +K\Sigma^{1/2}\eta  + B \zeta \geq \bm{0}, \ \text{ if } \gamma \ge \bm{0},\\
       &\mu + \gamma w + K\Sigma^{1/2}\sqrt{w}s + B \zeta \geq\mu+ w_u \gamma+K\Sigma^{1/2}\eta  + B \zeta \geq \bm{0}, \text{ if } \gamma \le \bm{0},\\
      &\mu + \gamma w + K\Sigma^{1/2}\sqrt{w}s + B \zeta \geq\mu+\gamma_{min} w_u \mathbf{1}+K\Sigma^{1/2}\eta  + B \zeta \geq \bm{0}, \text{ otherwise.}
\end{aligned}
\right.
\end{equation*}
}
\VS{
Hence,  $(w,s,\zeta)$ is a feasible solution of \eqref{rlb2}. This makes the optimal value of \eqref{TAthm}  a lower bound of the optimal value of  \eqref{rlb2}, which in turn implies that the optimal value of \eqref{TAthm} is also a lower bound of the optimal value of \eqref{OMDP}.
}
\end{proof}

  \section{Numerical Experiments}\label{Numerical}
  \PR{ We perform numerical experiments using SDPT3 solver through CVX package in MATLAB optimization toolbox, on a  machine equipped with an 11th Gen Intel(R) Core(TM) i7-11700T CPU @1.40 GHz (1392 Mhz), 8 Cores, 16 Logical processors with 16.0 GB RAM. \VS{In Section \ref{FishProb}, we consider an application of CCMDP in fisheries management and perform numerical experiments on randomly generated instances. 
  To rigorously assess the effectiveness of approximation methods for CCMDPs with varying structural properties, Section \ref{Garnet} presents numerical experiments on a special class of MDPs called Garnet to evaluate the approximation methods. 
  \RV{ Finally, Section \ref{gen_app_comp} compares the proposed approximations with general approximations developed in \cite{varagapriya2025convex}, thereby highlighting the advantage of the proposed approximations. }
  }}
  
   \subsection{Fisheries management problem}\label{FishProb}
   \VS{Hilsa (Tenualosa ilisha), a migratory fish native to the Bay of Bengal and connected rivers, is both a prized delicacy and a cultural icon in Bengal, Odisha, and Bangladesh. Its fishery provides economic support to a vast network of community-based and low-impact fishing practitioners, making it one of South Asia’s most valuable single-species fisheries, characterized by strong domestic demand and high export potential. However, overfishing, juvenile catch, habitat loss, pollution, climate change, and weak regulation have caused population declines, threatening ecological and economic stability. \RV{Surveys} classify the hilsa stocks into four states: A (Abundant), S (Stable), D (Declining), and E (Endangered). \RV{Each year }the government enforces a 3-months breeding-season ban, with possible extension based on the observed stock state \RV{from the yearly survey}. While longer bans help replenish stocks, they also reduce fishing incomes and may encourage illegal fishing. To avoid this situation, the government decides to compensate the affected families. The management cost $c_1(x, a)$ for a given population state $x$ and action $a$ includes expenses for compensation, enforcement, and monitoring. These costs are partially offset by annual registration fees $R_1(x, a)$ paid by fishing agencies and import duties $R_2(x, a)$ on hilsa brought in from neighboring countries to stabilize supply and prices. The net stage cost to the government for each state-action pair is therefore:
\begin{equation}\label{hilsa}
\tilde{c}(x, a)=c_1(x, a) - R_1(x, a) - R_2(x, a). 
\end{equation}
The cost vector $\tilde{c}$ is an $8\times 1$ vector where the entries of the cost vector are taken in the state-action order as \{$(A,a_1),(A,a_2),(S,a_1),(S,a_2),(D,a_1),(D,a_2),(E,a_1),(E,a_2)$\}. We follow the same ordering in all other relevant vectors.
To make this model more realistic, we model the cost and revenue components as random variables \RV{ due to continuous fluctuations in factors such as Hilsa market prices, fishing activity, demand for Hilsa, import market conditions, and administrative expenditures on monitoring and enforcement, among others, which influence the net cost defined in \eqref{hilsa}. At the same time, a country's economy can be characterized by broader macroeconomic conditions that vary over time and influence the behavior of these underlying factors. Consequently, the net cost can exhibit distinct distributional characteristics across varying economic states, and therefore, a single uncertainty model may not adequately capture such regime-dependent uncertainty. A mixture distribution, therefore, provides a natural framework for representing the uncertainty arising from changing macroeconomic environments.}}

\VS{
We assume that the transition probabilities are exactly known. Let $a_1$ denotes the standard three month ban and $a_2$ denotes the extra one month ban. We consider the following transition probability matrices for actions $a_1$ and $a_2$.
\begin{equation} \label{Hilsa-TP}
P(a_1)= 
\begin{pmatrix}
    0.7 & 0.25 & 0.05 & 0\\ 0.2 & 0.6 & 0.18 & 0.02 \\
    0.05 & 0.25 &0.55 & 0.15 \\
    0 & 0.08  & 0.27 & 0.65
    \end{pmatrix}, \
P(a_2) = \begin{pmatrix}
    0.82 & 0.16 & 0.02 & 0\\
    0.3 & 0.6 & 0.09 & 0.01 \\
    0.08 & 0.32 & 0.5 & 0.1\\
    0.01 & 0.12 & 0.32 & 0.55
\end{pmatrix}.
\end{equation}    
The transition probability matrices are constructed to reflect the ecological inertia of hilsa stocks, where population states typically persist from one year to the next. Therefore, we take larger diagonal probabilities. Transitions are restricted to adjacent states (improvement, no change, or further decline), since drastic one-step jumps are biologically implausible. Under the baseline three-month ban, Declining and Endangered states are “sticky,” with higher self-transition probabilities, capturing the difficulty of natural recovery once stocks fall. Under the extended ban, these diagonals are reduced and upward transition probabilities increased, representing the policy’s role in easing recovery and lowering the risk of prolonged depletion. Thus, the transition probability matrices defined by \eqref{Hilsa-TP} represent a realistic scenario (slow ecological change) with policy effects (shifts in recovery vs. decline).
}
\subsubsection{Cost under mixture of elliptical distributions}\label{cost_MEllp}
\VS{
 \RV{We assume that the country's economic conditions are classified into three discrete regimes, namely recession or slow economy (SE), stable economy(STE), and faster-growing (FGE). Conditional on each economic regime, we assume that the running cost vector follows a multivariate normal distribution, which is a special class of an elliptical distribution. Since the economic regime in any given year is uncertain, the uncertainty in the unconditional running cost vector can be modeled as a mixture of three multivariate normal distributions. We assume the mixing weight vector as $\bm{\pi} =(\pi_{SE},\pi_{STE},\pi_{FGE})=(0.1, 0.6, 0.3)$, which represents the probability distribution over the three economic regimes.}} 

 \RV{\VS{We generate synthetic mean vectors and covariance matrices for the normal distributions using a structured procedure designed to ensure consistency with the qualitative properties of the model.} As the STE regime has high probability, we first generate some meaningful realization of $\overline{c}_{1, STE}(x,a),\ \overline{R}_{1, STE}(x, a), \text{ and } \overline{R}_{2,STE}(x,a)$ for all $x\in \{A,S,D,E\},a \in \{a_1,a_2\}$ \VS{used in} \eqref{hilsa}. The realization are constructed to satisfy following qualitative conditions 
 \begin{itemize}
 \item extending ban causes more expenditure,
\item  managing $D,E$ cost more,
\item fishing revenue is proportional to the fish stock, and it decreases with extending ban as well,
\item the import revenue of the fish increases on low fish stock and an extended ban.
 \end{itemize} Using these realizations, the  mean net cost vector under the STE regime is given by \begin{align}\label{mean-formula}
     \mu_{STE}(x,a)=\overline{c}_{1,STE}(x,a)-\overline{R}_{1,STE}(x,a)-\overline{R}_{2,STE}(x,a).
 \end{align}
 Now, considering the assumption that SE and FGE exhibits poor and thriving economic activity, respectively, on the common uncertainty factors, we adjust the realizations of $\overline{c}_{1,STE}(x,a)$, $\overline{R}_{1,STE}(x,a)$, $\overline{R}_{2,STE}(x,a)$ using regime-specific scaling factors and get the mean vectors for SE and FGE regimes.}
\RV{ We assume that, conditional on every economic regime, the running cost vector has a common correlation matrix but regime-dependent standard deviations. Accordingly, the covariance matrix under the STE regime is defined as \begin{align}\label{cov-formula}
    \Sigma_{STE}=D(\sigma_{STE})RD(\sigma_{STE}) 
\end{align}  where R is the common correlation matrix and $D(\sigma_{STE})$ is the diagonal matrix whose diagonal is given by the standard deviation vector $\sigma_{STE}$. Similarly, $\Sigma_{SE},\text{ and } \Sigma_{FGE}$ are constructed using the same correlation matrix $R$  and their respective standard-deviation vectors. The  realizations of  $\overline{c}_{1, STE},\ \overline{R}_{1, STE}, \text{ and } \overline{R}_{2,STE}$ are as 
\[
\overline{c}_{1,STE}=
\begin{array}{c|cc}
    &a_1 &a_2  \\ \hline
A&175 &205 \\
S&200&210\\
D&240&250\\
E&280&282.5\\
\end{array},
\quad
\overline{R}_{1,STE}=
\begin{array}{c|cc}
     & a_1 & a_2 \\ \hline
A&350&337.5\\
S&300&292.5\\
D&215&210\\
E&140&135\\ 
\end{array},
\quad
\overline{R}_{2,STE}=
\begin{array}{c|cc}
   & a_1&a_2 \\ \hline
A&50&51\\
S&52.5&53.5\\
D&55&56\\
E&57.5&58.5\\
\end{array}.
\]
Now, since SE and FGE means the slow and fast-growing economic activity, respectively, we take $\overline{c}_{1,SE}=1.05\overline{c}_{1,STE},\overline{c}_{1,FGE}=0.98\overline{c}_{1,STE}, \ \overline{R}_{1,SE}=0.85\overline{R}_{1,STE},\overline{R}_{1,FGE}=1.15\overline{R}_{1,STE}, \text{ and } \overline{R}_{2,SE}=0.95\overline{R}_{2,STE}, \overline{R}_{2,FGE}=1.05\overline{R}_{2,STE}.$
Therefore, using the formula \eqref{mean-formula}, we obtain the mean vectors as follows 
\begin{gather*}
\mu_{SE}=(-161.25,-120.075,-94.875,-78.95,17,30.8,120.375,126.30),\\
    \mu_{STE}=(-225,-183.5,-152.5,-136,-30,-16,82.5,89),\\
    \mu_{FGE}=(-283.5,-240.775,-204.125,-186.75,-69.8,-55.3,53.025,60.175).\\
\end{gather*}
 For the covariance matrices defined by \eqref{cov-formula}, we choose the following regime-specific standard-deviation vectors as 
\begin{gather*}
    \sigma_{SE}=(4,3,3,3,4,4,3,3),\\
    \sigma_{STE}=(2.8,4.6,3.7,2.8,4.6,3.7,3.7,4),\\
    \sigma_{FGE}=(3.1,3.8,2.4,3.8,2.4,2.4,3.8,4)\\
\end{gather*}
and choose a common correlation matrix as
\[
R=\begin{bmatrix}
1.0000 & -0.0183 & 0.0094 & -0.1283 & 0.1950 & 0.0864 & 0.0740 & 0.0349\\
-0.0183 & 1.0000 & -0.0188 & 0.1455 & -0.2000 & 0.1168 & -0.0670 & -0.1055\\
0.0094 & -0.0188 & 1.0000 & -0.0804 & -0.1607 & -0.0632 & -0.0626 & 0.1010\\
-0.1283 & 0.1455 & -0.0804 & 1.0000 & -0.0048 & 0.0103 & -0.0420 & 0.1353\\
0.1950 & -0.2000 & -0.1607 & -0.0048 & 1.0000 & -0.0192 & -0.1419 & 0.0848\\
0.0864 & 0.1168 & -0.0632 & 0.0103 & -0.0192 & 1.0000 & 0.2084 & -0.0986\\
0.0740 & -0.0670 & -0.0626 & -0.0420 & -0.1419 & 0.2084 & 1.0000 & 0.0317\\
0.0349 & -0.1055 & 0.1010 & 0.1353 & 0.0848 & -0.0986 & 0.0317 & 1.0000
\end{bmatrix}.
\]
}

\VS{ We set $\epsilon=0.985$ and discount factor $\alpha=0.9$ for which the conditions of Lemma \ref{lemmathm} are satisfied.
We take the interpolation points as $0.5,0.55,0.6,0.65,0.7,0.75,0.8,0.85,0.9,0.95,0.9999999$ for piecewise linear approximation of the quantile function of the standard normal distribution on $[0.5,1-10^{-7}]$. For the above data, the optimal value of the LP problem  \eqref{MMDP3} is -68.4053, and it gives an upper bound on the optimal cost of the CCMDP  \eqref{MMDP2}. We take $0.5, 0.55, 0.6, 0.66, 0.7, 0.75,\\ 0.8, 0.85, 0.9, 0.95, 0.9999999$ as tangent points for the piecewise tangent approximation of the quantile function on $[0.5,1-10^{-7}]$. For the above data 
the optimal value of the LP problem \eqref{MMDP4} is 
-71.0568, and it gives a lower bound on the optimal cost of the CCMDP  \eqref{MMDP2}.
For this example, the Gap\% defined by \eqref{per-gap}  is $3.73\%$. Since the gap is small, we can use the optimal solution of the upper bound problem \eqref{MMDP3} to get the approximate optimal policy of the CCMDP problem \eqref{MMDP2} \VS{from} \eqref{opt_soln_formula}. For this example, we have 
\[
\rho^* =(0.3711,0.0000,0.0000,0.3662,0.0000,0.1755,0.0000,0.0873),
\]
which gives approximate stationary deterministic optimal policy as $u^*=(1, 0, 0, 1, 0, 1, 0, 1)$. According to policy $u^*$ in the state A , the government should put 3-months ban while at state $S$, $D$ and $E$, an extra month ban is required.
}
\subsubsection{Cost under normal mean-variance mixture distribution}
\RV{In  section \ref{cost_MEllp}, we classified the country's economic conditions into three discrete regimes. Here, we adopt a continuous representation of economic conditions, modeled by a random variable $W$, whose realizations capture different economic environments. We suppose that $\tilde{c}\mid { W=w} \sim \mathcal{N}(\mu+w\gamma,w\Sigma)$ for some $\mu,\gamma \in \mathbb{R}^8 $ and $\Sigma$ is a positive definite matrix. Thus, the unconditional running cost vector follows an NMVM distribution, given by $\tilde{c} \sim \text{NMVM}_8(\mu,\gamma,\Sigma,W).$
 We generate an instance of $\mu$ in a similar way the mean vectors considered  for the mixture of elliptical distributions. In particular, for this application we take $\mu$ as the average of mean vectors considered in   section \ref{cost_MEllp} so that it preserves the qualitative characteristics of the model. Therefore the instance of $\mu$ is given by  
\begin{gather*}
    \mu=(-223.25,-181.45,-150.50,-133.90,-27.60,-13.50,85.30,91.825).
\end{gather*} We consider the vector $\gamma$, which determines the sensitivity of the conditional mean cost vector $\mu$ to changes in the economic condition $W$. We consider the following randomly generated $\gamma$ as
\begin{gather*}
    \gamma=(0.9542,0.2815,0.0319,0.2304,0.3569,0.7111,0.6627,0.6246).
\end{gather*}}
\RV{We generate the positive definite matrix $\Sigma$ with the same correlation matrix $R$ as used in section \ref{cost_MEllp} and a standard-deviation vector $\sigma=(3.3,3.8,3.03,3.2,3.66,3.36,3.50,3.66)$ using  \eqref{cov-formula}. }
\RV{Further for the numerical instance we assume that the operational range of economic measures $W$ is bounded and takes the values in the interval $[10,10.5]$.} Assumptions \ref{ASSMW} is satisfied for the above data. In order to satisfy the conditions of Theorems \ref{LBNMVMTHM} and \ref{UBNMVMTHM}, we take $\epsilon=0.985$.
For the above data, the optimal values of the SOCP problems \eqref{eqn12} and \eqref{lob} are -103.6510 and -104.4306, respectively. These values give the upper and lower bounds on the optimal value of the CCMDP \eqref{OMDP}, \VS{respectively}, resulting in a percentage gap of 0.74\%.

 Note that for the above data,  the lower bound approximation problem \eqref{TAthm} is not applicable because some entries of $\Sigma^{1/2}$ are negative.
 Since, the gap is very small, we can use the optimal solution of the upper bound problem \eqref{eqn12}, to obtain the approximate optimal policy of the CCMDP \eqref{OMDP}. In this example, we have
\[
\rho^*=(0.3711,0.0000,0.0000,0.3662,0.0000,0.1755,0.0000,0.0873)\VS{,}
\]
and the approximate stationary optimal policy \VS{from \eqref{opt_soln_formula} is given by}
\[u^*=(1,0,0,1,0,1,0,1).\]
\RV{ According to policy $u^*$ in the state A , the government should put 3-months ban while at state $S$, $D$ and $E$, an extra month ban is required.}

\subsubsection{Sensitivity Analysis on Transition Probabilities}
\RV{ In the above two subsections, we consider the running cost vector to be uncertain while assuming the transition probabilities to be known. Although the transition probabilities were generated to reflect realistic patterns of state transitions in Hilsa fish, the underlying dynamics do not follow strict physical rules and may therefore differ slightly from the true transition dynamics. Therefore, we examine the changes in the optimal solution upon perturbing the transition probabilities within the range
\[
[(1-\delta')P_{s_1,s_2}(a),(1+\delta')P_{s_1,s_2}(a)],
\quad \forall\,s_1,s_2\in X,\ a\in A,
\]
for different values of $\delta'\in[0,0.3]$, while ensuring that the perturbed transition probabilities remain nonnegative and sum to one for each state-action pair. Note that the range $[0,0.3]$ allows the entries to perturb up to 30\% at most. The observations in Table \ref{tab:perturbabtion} report that small perturbations in the transition probabilities do not significantly affect the resulting optimal policy. This indicates that the qualitative structure of the optimal policy is relatively insensitive to the small perturbations considered in the transition probabilities. \VS{Although for $\delta' \ge 0.15$, we obtain a randomized decision rule at state $A$, it selects action $a_1$ with high probability, which is consistent with our approximate optimal policy.
} }

\begin{table}[h]
\centering
\caption{Sensitivity of the Optimal Solution to Perturbations in Transition Probabilities}
\label{tab:perturbabtion}

\scriptsize
\setlength{\tabcolsep}{7pt}
\renewcommand{\arraystretch}{1.25}
\begin{threeparttable}

\begin{tabular}{c@{\hspace{ 2 pt}}|c@{\hspace{ 2 pt}}c@{\hspace{ 2 pt}}|c@{\hspace{ 2 pt}}c@{\hspace{ 2 pt}}}
\toprule

& \multicolumn{2}{c|}{\makecell{Mixture of elliptically \\ symmetric distribution}}
& \multicolumn{2}{c}{NMVM distribution} \\
\cline{2-5}
 \textbf{$\delta'$ values}
& \makecell{Gap (\%)}
& \makecell{Approx. Optimal\\ Solution($u^*$)}
& \makecell{Gap (\%)}
& \makecell{Approx. Optimal\\ Solution($u^*$)}
\\
\midrule
$\delta'=0$& 3.7324&$(1,0,0,1,0,1,0,1)$& 0.7465&$(1,0,0,1,0,1,0,1)$\\
$\delta'=0.0185$& 3.7367&$(1,0,0,1,0,1,0,1)$& 0.7466&$(1,0,0,1,0,1,0,1)$\\
$\delta'=0.0215$& 3.73&$(1,0,0,1,0,1,0,1)$& 0.7416&$(1,0,0,1,0,1,0,1)$\\
$\delta'=0.0534$& 3.7630&$(1,0,0,1,0,1,0,1)$& 0.7511&$(1,0,0,1,0,1,0,1)$\\
$\delta'=0.0653$& 3.8364&$(1,0,0,1,0,1,0,1)$& 0.7598&$(1,0,0,1,0,1,0,1)$\\
$\delta'=0.0716$& 3.7649&$(1,0,0,1,0,1,0,1)$& 0.752&$(1,0,0,1,0,1,0,1)$\\
$\delta'=0.0980$& 3.7355&$(1,0,0,1,0,1,0,1)$& 0.7455&$(1,0,0,1,0,1,0,1)$\\
$\delta'=0.1$& 3.6878&$(1,0,0,1,0,1,0,1)$& 0.7392&$(1,0,0,1,0,1,0,1)$\\
$\delta'=0.1585$& 4.2666&$(1,0,0,1,0,1,0,1)$& 0.8182&$(0.9642,0.0358,0,1,0,1,0,1)$\\
$\delta'=0.2074$& 3.8317&$(1,0,0,1,0,1,0,1)$& 0.7718&$(0.9429,0.0571,0,1,0,1,0,1)$\\
$\delta'=0.2860$& 3.49&$(1,0,0,1,0,1,0,1)$& 0.71&$(0.9032,0.0967,0,1,0,1,0,1)$\\
\bottomrule
\end{tabular}
\end{threeparttable}
\end{table}

\subsection{Random MDPs (Garnet)}\label{Garnet} 
\VS{To assess the effectiveness of our approximations, we evaluate them on randomly generated instances from a structured family of synthetic MDPs known as Garnet. They are often used for testing purposes \cite{Varagpriya2023}. We construct the transition probabilities using the similar procedures given in \cite{ElAsri}.  
Let $|B_f|$ be the branching factor which denotes the number of states reachable on choosing any action $a$ at any state $x$.
\RV{For each state action pair $(x,a)$, we randomly draw $|B_f|$ states and sort them in increasing order. This  can done using the MATLAB function \textbf{sort(randperm($|X|, |B_f|$))}. The sorted states are denoted as $ (x_i)_{i=1}^{|B_f|}$. We again randomly draw $|B_f|-1$ elements from the interval $(0,1)$ and sort them in increasing order. We use the function \textbf{sort([rand($|B_f|$ - 1, 1); 0; 1])} for this purpose. We denote these elements by $(q^i)_{i=1}^{|B_f|-1}$. We set $q^0=0 \text{ and } q^{|B_f|}=1$. The transition probabilities are defined as }
\[
    P_{xax'}=
    \begin{cases}
        &q^i-q^{i-1},\quad \text{ if } x'=x_i,i=1,2,\dots,|B_f|,\\
        &0, \quad \text{ otherwise. }
    \end{cases}
\]
Thus, the randomly generated transition matrices give different MDPs. The value of $|B_f|$ defines whether transition probability is sparse or dense. 
We generate random MDP instances with $(|X|,|A|)\in\{(60,10),(120,15),(150,20)\}$ for both mixture of elliptically symmetric distributions and NMVM distributions. For each instance, we evaluate the lower and upper bound approximations in terms of their optimal objective values and CPU times, and report the resulting percentage gap together with the corresponding theoretical bound on the gap. The cardinality of $B_f$ is also randomly selected as an integer from $[20,60]$, $[20,120]$, or $[20,150]$, depending on whether the number of states is $60$, $120$, or $150$, respectively.
}

\RV{
For the mixture of elliptically symmetric distributions, we consider a mixture of three normal distributions with weight vector $\bm{\pi}=(0.2,0.3,0.5)$. For each instance, the mean vectors and covariance matrices of the three component distributions are generated randomly. Specifically, the entries of the mean vectors $\mu_i$, $i=1,2,3$, are generated using the MATLAB function \textbf{500+50* rand($|\mathcal{K}|,1$)}, generating $|\mathcal{K}|$ dimensional vectors with entries from the interval $[500,550]$. The covariance matrices $\Sigma_i$, $i=1,2,3$, are generated using a user-defined procedure that produces positive definite matrices with a prescribed minimum eigenvalue and a predetermined sign pattern for the entries of their square-root matrices. Specifically, the procedure first generates a random matrix with entries of the desired signs, then constructs a symmetric matrix from it, adjusts its minimum eigenvalue to obtain a positive-definite matrix, and then squares it, yielding the covariance matrix with the desired sign pattern of the entries of its square root. In all numerical experiments, the minimum eigenvalue is fixed at $50$, while the sign pattern of the entries of $\Sigma_i^{1/2}$ is selected arbitrarily.
}

\RV{
Table~\ref{tab:random_discounted_ellip} reports the resulting percentage gaps, CPU times, and theoretical bounds for the considered instances. It also records the effect of the number of interpolation and tangent points on the quality of the approximations. \PR{ For the intervals $[0.5,1-\delta_{1i}],\ [0.5,1-\delta_{2i}](\ i=1,\ldots,K)$ with very small $\delta_{1i}=\delta_{1i}=10^{-7}$, we first consider the partitions
 $\{0.5, 0.6, 0.7, 0.8, 0.9, 1-\delta_{1i}\}$ and $\{0.5, 0.6, 0.7, 0.8, 0.9, 1-\delta_{2i}\}$, corresponding to $N=6$ interpolation and tangent points.} We then successively refine each sub-interval by dividing it equally, resulting in $N=11$ and $N=21$ points. The average gaps across all observed instances are 4.76\%, 4.32\%, and 3.89\% when $N=6, N=11$, and $N=21$, respectively, whereas the average theoretical bound on gaps are 16.57\%, 16.61\%, 16.68\% for $N=6, N=11$, and $N=21$, respectively. \VS{Thus, we observe a significant reduction in the gap obtained by solving our approximations as compared to the one derived using extremal bounds.}
As reported in Table~\ref{tab:random_discounted_ellip}, increasing the number of interpolation and tangent points consistently reduces the observed percentage gap across the tested instances. This indicates that refining the approximation grid improves the tightness of the proposed lower and upper approximations. The CPU times, however, remain of the same order across the three choices of $N$, suggesting that the improvement in approximation quality is achieved without a substantial increase in computational time for the tested instances. The reported instances also exhibit noticeable variation in the percentage gaps; in particular, the observed gaps range from approximately $1\%$ to $14\%$ across the tested instances, indicating that the performance of the proposed approximations may depend on the underlying distributional parameters. 
}

\vspace{1 em}
\RV{
For the NMVM case, we generate the mean vector $\mu$ randomly, with its entries drawn from $[40,50]$. For the vector $\gamma$, we consider three cases: $\gamma$ with entries of both signs, with entries drawn from $[-0.01,0.99]$; $\gamma\geq \bm{0}$, with entries drawn from $[0,0.1]$; and $\gamma\leq \bm{0}$, with entries drawn from$[-0.1,0]$. We also randomly draw $w_u$ and $w_l$ from the intervals $[10.5,10.6]$ and $[10,10.1]$, respectively, for each instance and set the minimum eigenvalue of the covariance matrices to $50$. In all cases, the entries are generated using the MATLAB function \textbf{rand}, with appropriate scaling and shifting to obtain the specified ranges of the entries.
}
\RV{These choices ensure that the conditions on $\epsilon$ given in the Theorems \ref{LBNMVMTHM}, \ref{UBNMVMTHM} and \ref{ALTBDTHM} are satisfied, with $\epsilon=0.985$ in the considered experiments. The covariance matrix $\Sigma$ is generated using the same user-defined procedure described for the mixture of elliptically symmetric distributions. The numerical results are reported in Tables~\ref{tab:random_discounted_rand_sigma} and~\ref{tab:random_discounted_pos_sigma}.
}

\RV{
Table~\ref{tab:random_discounted_rand_sigma} reports the results for the case in which the entries of $\Sigma^{1/2}$ are allowed to have arbitrary signs. Accordingly, the reported percentage gaps correspond to the upper and lower bound approximations in \eqref{eqn12} and \eqref{lob}, respectively. Within the tested instances the average percentage gaps are 0.236\%, 0.189\%, 7.65\% when $\gamma \ge \bm{0},\gamma \le \bm{0},$ and $\gamma$ has entries of arbitrary sign, respectively, highlighting significant improvement from the corresponding average theoretical bounds 309.082\%, 316.620\%, 368.078\% when $\gamma \ge \bm{0},\gamma \le \bm{0},$ and $\gamma$ has entries of arbitrary sign, respectively. The reported results in the Table \ref{tab:random_discounted_rand_sigma} also exhibit substantial variation in the percentage gaps of 0.158\% to 0.570\%, 0.109\% to 0.536\%, 3.929\% to 22.115\% when $\gamma \ge \bm{0},\gamma \le \bm{0},$ and mixed-sign$\gamma$ respectively, across the all tested instances, indicating that the tightness of the approximations may depend on the underlying distributional parameters.
Unlike Table ~\ref{tab:random_discounted_rand_sigma},  Table~\ref{tab:random_discounted_pos_sigma} reports the results only for the instances in which the entries of $\Sigma^{1/2}$ are non-negative, thereby satisfying Assumption~\ref{ASSMW}. In this setting, we compare the two lower-bound approximations given by \eqref{lob} and \eqref{TAthm} using their corresponding percentage gaps. The average gaps corresponding to lower bound \eqref{lob} across the tested instances are 0.427\%, 0.331\%, 9.299\% when $\gamma \ge \bm{0},\gamma \le \bm{0},$ and $\gamma$ has entries of mix-sign, respectively, and for the lower bound \eqref{TAthm} the average gaps are 1.245\%, 1.246\%, 4.235\% for the cases of $\gamma \ge \bm{0},\gamma \le \bm{0},$ and mixed-sign $\gamma$. For the tested instances in which all entries of $\gamma$ are non-negative or all entries are non-positive, the approximation in \eqref{lob} generally yields a smaller percentage gap than \eqref{TAthm}. In contrast, for the instances in which $\gamma$ contains entries of both signs, \eqref{TAthm} generally provides a smaller percentage gap than \eqref{lob}. Moreover, in several such instances, \eqref{TAthm} remains relatively tight when the gap associated with \eqref{lob} is comparatively large. These observations illustrate that the relative performance of the two lower-bound approximations can depend on the sign pattern of~$\gamma$. However, these are completely empirical observations.
}

\RV{
 Both cases, a mixture of elliptically symmetric distributions, and NMVM distribution report a variation in the percentage gap across the tested instances. At the same time, an interesting empirical pattern is observed with respect to the covariance matrix. In particular, the instances with relatively small off-diagonal entries in the covariance matrices tend to yield smaller percentage gaps. This observation suggests that the dependence structure captured by the covariance matrices may affect the tightness of the proposed approximations, although a diagonal covariance matrix does not, by itself, render the CCMDP convex. However, this observation is empirical and is not intended to establish a general relationship between the off-diagonal entries and the approximation gap.
}


\newgeometry{
    left=1.0cm,
    right=1.0cm,
    top=1.5cm,
    bottom=0cm
}
\begin{table}[p]
\centering
\rotatebox{90}{%
\begin{minipage}{0.97\textheight}
\centering
\caption{Performance of random CCMDPs under Mixture of Elliptically Symmetric distributions}
\label{tab:random_discounted_ellip}

\scriptsize
\setlength{\tabcolsep}{7pt}
\renewcommand{\arraystretch}{1.25}

\begin{threeparttable}

\begin{tabular}{c@{\hspace{2pt}}c|cccc@{\hspace{2 pt}}c@{\hspace{2 pt}}c|cccc@{\hspace{2 pt}}c@{\hspace{2 pt}}c|cccc@{\hspace{2 pt}}c@{\hspace{2 pt}}c}
\toprule
 & 
& \multicolumn{6}{c|}{$N=6$}
& \multicolumn{6}{c|}{$N=11$}
& \multicolumn{6}{c}{$N=21$} \\
\cline{3-20}
 &\textbf{Instances}
& \multicolumn{2}{c}{Lower Bound (LB)}
& \multicolumn{2}{c}{Upper Bound (UB)}
& Gap(\%)
&ThGap(\%)
& \multicolumn{2}{c}{Lower Bound (LB)}
& \multicolumn{2}{c}{Upper Bound (UB)}
& Gap(\%)
&ThGap(\%)
& \multicolumn{2}{c}{Lower Bound (LB)}
& \multicolumn{2}{c}{Upper Bound (UB)}
& Gap(\%) 
&ThGap(\%)\\
&
& Opt. & CPU(s)
& Opt. & CPU(s)
&&
& Opt. & CPU(s)
& Opt. & CPU(s)
&&
& Opt. & CPU(s)
& Opt. & CPU(s)
& &\\
\midrule
\multirow{15}{*}{\rotatebox{90}{\textbf{States=60, Action=10}}}
&1 &513.3619&0.3061&529.7782&0.3091&3.20&12.24&513.3902&0.3279&528.2525&0.3366&2.89&12.26&513.4049&0.3670&526.9053&0.3881&2.63&12.29\\
&2  &511.7826&0.2976&528.4443&0.3060&3.26&12.20&511.8105&0.3222&526.9061&0.3276&2.95&12.23&511.8256&0.3735&525.4053&0.3726&2.65&12.26\\
& 3 & 512.9200 & 0.3029 & 519.4074 & 0.3057 & 1.26&11.80 & 512.9347 & 0.3295 & 518.8211 & 0.3279 & 1.15& 11.82& 512.9414 & 0.3709 & 518.4625 & 0.3731 & 1.08 &11.85\\
& 4 & 513.7050 & 0.3061 & 520.5623 & 0.3337 & 1.33&11.84 & 513.7202 & 0.3276 & 519.9095 & 0.3282 & 1.20&11.86 & 513.7276 & 0.3753 & 519.3404 & 0.3841 & 1.09 &11.89\\
&5 &512.5382&0.2964&529.2266&0.3026&3.26&11.85&512.5702&0.3207&527.6963&0.3313&2.95&11.87&512.5874&0.3592&526.1536&0.3777&2.65&11.90\\
&6  &513.0840&0.3139&560.4888&0.3314&9.24&19.92&513.1571&0.3404&556.1419&0.3412&8.38&19.98&513.1923&0.3754&551.5906&0.4024&7.48&20.08\\
&7  &513.9381&0.2981&583.0560&0.3088&13.45&22.10&514.0445&0.3332&576.7934&0.3410&12.21&22.17&514.0942&0.3722&569.8725&0.3854&10.85&22.28\\
&8  &513.3018&0.2892&529.6528&0.2983&3.19&14.60&513.3295&0.3210&528.1486&0.3359&2.89&14.63&513.3443&0.3758&526.8688&0.3864&2.63&14.68\\
&9  &512.5307&0.3033&529.0693&0.3179&3.23&14.53&512.5595&0.3270&527.5493&0.3434&2.92&14.56&512.5747&0.3785&526.1077&0.3818&2.64&14.61\\
&10  &513.3633&0.3094&529.5988&0.3133&3.16&14.62&513.3921&0.3268&528.0239&0.3422&2.85&14.66&513.4070&0.3747&526.9229&0.3860&2.63&14.71\\
&11  &512.2722&0.3087&539.0120&0.3230&5.22&17.43&512.3153&0.3286&536.5537&0.3243&4.73&17.48&512.3374&0.3696&534.1362&0.3703&4.25&17.55\\
&12 &512.7949&0.2990&539.5838&0.3080&5.22&17.09&512.8376&0.3254&537.1158&0.3305&4.73&17.14&512.8599&0.3606&534.6064&0.3686&4.24&17.21\\
&13 &513.3366&0.3006&582.3769&0.3061&13.45&21.95&513.4193&0.3483&576.1156&0.3372&12.21&22.03&513.4621&0.7239&569.3968&0.7200&10.89&22.14\\
&14 &512.8636&0.3066&539.7763&0.3212&5.25&17.04&512.9076&0.3262&537.2915&0.3360&4.75&17.09&512.9301&0.3742&534.7962&0.3900&4.26&17.16\\
&15 &513.7139&0.3111&561.8824&0.3294&9.38&19.57&513.7848&0.3255&557.5207&0.3341&8.51&19.63&513.8172&0.3626&552.7520&0.3857&7.58&19.72\\
\midrule
\multirow{15}{*}{\rotatebox{90}{\textbf{States=120, Action=15}}}&1  &511.0381&0.4090&517.9537&0.4488&1.35&14.14&511.0466&0.4205&517.3094&0.4453&1.23&14.17&511.0510&0.4910&516.7963&0.4930&1.12&14.21\\
&2  &510.9837&0.5454&517.8156&0.5771&1.34&14.14&510.9927&0.5967&517.2231&0.6151&1.22&14.17&510.9972&0.6632&516.7106&0.6612&1.12&14.21\\
&3  &511.0192&0.4819&517.8435&0.4885&1.34&14.11&511.0279&0.4988&517.2671&0.5418&1.22&14.14&511.0323&0.5552&516.7495&0.5725&1.12&14.18\\
&4  &511.4117&0.5337&533.6186&0.5761&4.34&18.76
   &511.4321&0.5608&531.5853&0.6574&3.94&18.82
   &511.4428&0.6243&529.7119&0.6868&3.57&18.90\\

&5  &511.3106&0.4714&533.1559&0.5068&4.27&18.69
   &511.3312&0.4968&531.1651&0.5731&3.88&18.74
   &511.3405&0.5569&529.5122&0.6120&3.55&18.82\\
   
&6 &511.3744&0.4513&553.3926&0.4946&8.22&27.28
   &511.4090&0.5037&549.5799&0.5340&7.46&27.38
   &511.4284&0.5462&545.6484&0.6239&6.69&27.52\\
&7 &510.5747&0.5189&517.3882&0.5658&1.33&14.17&510.5832&0.5601&516.7981&0.6220&1.22&14.20&510.5875&0.6182&516.2972&0.6452&1.12&14.24\\
&8  &510.4850&0.4614&517.1472&0.4782&1.31&14.13&510.4938&0.4929&516.6076&0.5667&1.20&14.16&510.4981&0.5719&516.1607&0.5631&1.11&14.20\\
&9  &510.6899&0.4837&517.3952&0.4806&1.31&14.12&510.6983&0.5076&516.8646&0.5723&1.21&14.15&510.7032&0.5876&516.3452&0.5871&1.10&14.20\\
&10 &511.5267&0.3667&553.4969&0.3891&8.20&27.30
   &511.5605&0.3819&549.6900&0.4115&7.45&27.40
   &511.5777&0.4383&545.7228&0.4861&6.67&27.54\\

&11 &511.5152&0.5331&553.7361&0.5619&8.25&27.29
   &511.5495&0.5265&549.9200&0.5727&7.50&27.39
   &511.5675&0.5979&545.9448&0.6819&6.72&27.53\\

&12 &511.2969&0.3737&533.6494&0.4122&4.37&18.71
   &511.3185&0.4115&531.6075&0.4576&3.97&18.77
   &511.3289&0.4546&529.6380&0.4943&3.58&18.85\\

&13 &510.9190&0.4799&533.0749&0.5479&4.34&18.74
   &510.9394&0.5253&531.0317&0.6091&3.93&18.80
   &510.9498&0.5949&529.1746&0.6394&3.57&18.88\\

&14&511.2884&0.4601&571.4419&0.4935&11.77&31.38
   &511.3350&0.4771&566.0062&0.5309&10.69&31.51
   &511.3575&0.5525&560.1259&0.5903&9.54&31.68\\

\midrule
\multirow{15}{*}{\rotatebox{90}{\textbf{States=150, Action=20}}}&1  &510.0798&0.5651&517.0722&0.6815&1.37&12.70&510.0861&0.6231&516.4080&0.6723&1.24&12.71&510.0895&0.6872&515.9010&0.6613&1.14&12.73\\
&2  &510.3471&0.7680&517.2528&0.8566&1.35&12.81&510.3537&0.7898&516.6512&0.8591&1.23&12.82&510.3571&0.8661&516.1424&0.8916&1.13&12.83\\
&3 &510.4367&0.7980&533.1412&1.0521&4.45&15.55&510.4538&0.8395&531.0938&1.0714&4.04&15.58&510.4623&0.9242&528.9407&1.0982&3.62&15.64\\
&4 &510.7976&0.8834&533.0252&0.9702&4.35&15.53&510.8138&0.9713&531.0074&1.1283&3.95&15.57&510.8220&1.1187&529.1636&1.2313&3.59&15.62\\
&5  &509.9512&0.8127&516.9190&0.8888&1.37&12.81&509.9570&0.8295&516.2382&0.9393&1.23&12.82&509.9600&0.8754&515.7785&0.9358&1.14&12.84\\
&6  &510.0404&0.8213&516.8987&0.9239&1.34&12.86&510.0471&0.8328&516.3201&0.9460&1.23&12.88&510.0505&0.8850&515.8308&0.9602&1.13&12.89\\
&7  &509.4874&0.8172&516.3115&0.9427&1.34&12.85&509.4942&0.8460&515.7516&0.9622&1.23&12.86&509.4975&0.9147&515.2472&0.9288&1.13&12.87\\
&8  &510.3430&0.7381&539.5640&0.9517&5.73&16.03&510.3630&0.7938&536.8979&1.0592&5.20&16.06&510.3732&0.8739&534.3208&0.9887&4.69&16.12\\
&9  &510.8558&0.6771&540.0447&0.8337&5.71&16.08&510.8756&0.7294&537.3803&0.9297&5.19&16.12&510.8854&0.8366&534.8477&0.9227&4.69&16.17\\
&10  &510.4670&0.7331&539.7758&0.9173&5.74&16.01&510.4878&0.7771&537.1092&1.0557&5.21&16.05&510.4982&0.8552&534.4369&1.0298&4.69&16.10\\
&11 &510.3647&0.5378&539.6579&0.6627&5.74&16.04&510.3846&0.5682&536.9895&0.6750&5.21&16.08&510.3949&0.6537&534.4264&0.7399&4.71&16.13\\
&12 &509.8279&0.7375&539.2735&0.8905&5.78&16.05&509.8470&0.7401&536.6032&0.9415&5.25&16.09&509.8566&0.8407&533.9001&0.9795&4.72&16.14\\
&13 &510.5456&0.6944&563.2948&0.8627&10.33&21.60&510.5756&0.7549&558.5503&0.8956&9.40&21.67&510.5911&0.7984&553.5408&1.0740&8.41&21.76\\
&14 &510.2569&0.8612&562.8670&0.9859&10.31&21.48&510.2883&0.9437&558.1237&1.0417&9.37&21.55&510.3050&1.1010&553.2629&1.2561&8.42&21.65\\
&15 &510.2233&0.6565&532.6374&0.8056&4.39&15.54&510.2389&0.6964&530.5854&0.8516&3.99&15.58&510.2471&0.7593&528.6560&0.8819&3.61&15.63\\

\bottomrule

\end{tabular}
\begin{tablenotes}
   \item \footnotesize \textit{Note:} The Gap$\%$ is the percentage gap given by the formula \ref{THGAP}. For each instance, all problem parameters are kept
fixed.
Lower Bound and Upper Bound denote the optimal values of problems
\eqref{MMDP4} and \eqref{MMDP3}, respectively. ThGap(\%) is the percentage gap obtained using the extreme lower and upper bound from \eqref{TGeqn4} and \eqref{TGeqn3}, respectively and it gives bound on the Gap\% as well.
\end{tablenotes}
\end{threeparttable}
\end{minipage}%
}
\end{table}


\clearpage

\newgeometry{
    left=2.0 cm,
    right=2.0 cm,
    top=2.0cm,
    bottom=1 cm
}

\begin{table}[p]
\rotatebox{90}{%
\begin{minipage}{0.97\textheight}
\centering
\centering
\caption{Performance of random CCMDPs under the NMVM distribution (Entries of $\Sigma^{1/2}$ are of random sign)}
\label{tab:random_discounted_rand_sigma}

\begin{threeparttable}

\begin{tabular}{c@{\hspace{2pt}}c|cc@{\hspace{2pt}}cc|cc@{\hspace{2pt}}cc|cc@{\hspace{2pt}}cc}
\toprule

&& \multicolumn{4}{c|}{\textbf{$\gamma \geq \bm{0}$}}
& \multicolumn{4}{c|}{\textbf{$\gamma \leq \bm{0}$}}
& \multicolumn{4}{c}{\textbf{Mixed-sign $\gamma$}}
\\

&\textbf{Instance}
& \textbf{Lower Bound }
& \textbf{Upper Bound}
& \textbf{Gap $\%$}
& \textbf{ThGap(\%)}
& \textbf{Lower Bound }
& \textbf{Upper Bound }
& \textbf{Gap$\%$}
&\textbf{ThGap(\%)}
& \textbf{Lower Bound}
& \textbf{Upper Bound}
& \textbf{Gap$\%$}
&\textbf{ThGap(\%)}
\\
\midrule 
\multirow{10}{*}{\rotatebox{90}{\textbf{States=60, Action=10}}}
&1  & 45.6743 (1.56) & 45.7815 (1.63) & 0.235 &130.17& 44.6232 (1.53) & 44.7052 (1.58) & 0.184& 132.99& 44.2528 (0.66) & 46.0423 (1.52) & 4.044&164.16 \\
&2  & 45.5091 (1.54) & 45.6114 (1.56) & 0.225&130.25 & 44.5496 (1.51) & 44.6300 (1.61) & 0.180 & 132.81& 44.1590 (0.68) & 45.9444 (1.61) & 4.043 & 164.39\\
&3  & 45.5435 (1.55) & 45.6499 (1.61) & 0.234 & 130.43& 44.5277 (1.60) & 44.6098 (1.67) & 0.184& 133.39& 44.1130 (0.68) & 45.9369 (1.58) & 4.135& 165.01\\
&4  & 53.0404 (1.43) & 53.3392 (1.58) & 0.563&759.47 & 52.0368 (1.46) & 52.3123 (1.74) & 0.529& 778.99& 44.0786 (0.64) & 53.8264 (1.71) & 22.115 &810.73\\
&5  & 45.7135 (1.53) & 45.8151 (1.55) & 0.222&129.27 & 44.6838 (1.58) & 44.7612 (1.62) & 0.173 & 132.24& 44.3291 (0.68) & 46.0706 (1.60) & 3.929& 162.66\\
&6  & 45.7190 (1.50) & 45.8228 (1.50) & 0.227 &130.25& 44.7220 (1.51) & 44.8023 (1.65) & 0.180&133.29 & 44.3130 (0.66) & 46.1092 (1.69) & 4.053&164.20 \\
&7  & 45.8670 (1.71) & 45.9711 (1.76) & 0.227 &131.79& 44.8278 (1.68) & 44.9072 (1.74) & 0.177&134.93 & 44.4774 (0.68) & 46.2262 (1.69) & 3.932 &165.91\\
&8  & 46.3092 (1.61) & 46.4286 (1.81) & 0.258& 157.79& 45.3083 (1.63) & 45.4060 (1.74) & 0.216&161.63 & 44.3876 (0.63) & 46.7656 (1.79) & 5.357 & 191.49\\
&9  & 46.3456 (1.60) & 46.4642 (1.61) & 0.256 & 158.33& 45.3081 (1.63) & 45.4038 (1.62) & 0.211&162.20 & 44.3976 (0.64) & 46.7598 (1.62) & 5.321&192.02 \\
&10 & 46.2801 (1.68) & 46.4012 (1.60) & 0.262 & 157.83& 45.2286 (1.61) & 45.3257 (1.70) & 0.215&161.58 & 44.3172 (0.64) & 46.6922 (1.69) & 5.359 &190.94\\
&11 & 53.3079 (1.50) & 53.6118 (1.52) & 0.570& 750.70& 52.2613 (1.46) & 52.5414 (1.88) & 0.536 &768.30& 44.3404 (0.67) & 54.0831 (1.84) & 21.973 &799.79\\
&12 & 49.9279 (1.60) & 50.1502 (1.76) & 0.445 &375.64& 48.8569 (1.57) & 49.0545 (1.79) & 0.404 &384.50& 44.2301 (0.68) & 50.5616 (1.69) & 14.315& 414.80\\
&13 & 49.9806 (1.53) & 50.2028 (1.47) & 0.445&376.62& 48.9305 (1.42) & 49.1283 (1.76) & 0.404 &385.51& 44.2835 (0.68) & 50.5942 (1.66) & 14.251 &415.47\\

\midrule

\multirow{10}{*}{\rotatebox{90}{\textbf{States=120, Action=15}}}

&1  & 44.1479 (34.69) & 44.2262 (35.49) & 0.178&221.23 & 43.1321 (34.74) & 43.1873 (34.76) & 0.128& 226.63& 42.5946 (3.20) & 44.6185 (36.73) & 4.751 &280.59\\
&2  & 44.0655 (35.26) & 44.1422 (36.09) & 0.174 &221.23& 43.0446 (35.98) & 43.0989 (35.18) & 0.126 &226.72& 42.4907 (4.03) & 44.5941 (39.16) & 4.950 &273.85\\
&3  & 44.0806 (36.89) & 44.1600 (38.25) & 0.180 &221.35& 43.0748 (36.75) & 43.1310 (34.19) & 0.131 &226.85& 42.5240 (3.23) & 44.6055 (40.34) & 4.895&281.14 \\
&4  & 44.0249 (39.13) & 44.1026 (36.05) & 0.176&221.65 & 43.0123 (38.23) & 43.0678 (33.94) & 0.129 &226.79& 42.4623 (4.44) & 44.5508 (37.35) & 4.918 &282.23\\
&5  & 44.1077 (38.44) & 44.1878 (36.36) & 0.182 &221.34& 43.1133 (38.17) & 43.1698 (37.03) & 0.131&227.10 & 42.4859 (4.31) & 44.6477 (41.94) & 5.088 & 281.85\\
&6  & 45.3659 (37.82) & 45.4655 (37.88) & 0.220 &243.12& 44.3319 (39.22) & 44.4075 (37.67) & 0.171&249.62 & 42.4645 (4.44) & 45.7539 (42.44) & 7.746 &304.68\\
&7  & 44.0909 (36.44) & 44.1702 (37.38) & 0.180 &220.61& 43.0821 (36.54) & 43.1377 (35.07) & 0.129 &226.44& 42.5014 (4.26) & 44.6022 (38.72) & 4.943& 280.42\\
&8  & 44.2120 (61.13) & 44.2892 (54.67) & 0.175& 221.49& 43.2000 (58.70) & 43.2542 (59.84) & 0.125 &226.66& 42.6246 (5.75) & 44.7053 (73.45) & 4.882&282.16\\
&9  & 44.0707 (57.12) & 44.1494 (60.71) & 0.179 &221.16& 43.0525 (58.93) & 43.1090 (49.43) & 0.131 &227.05& 42.4931 (6.73) & 44.6051 (70.18) & 4.970 &282.17\\
&10 & 45.4282 (37.62) & 45.5257 (37.66) & 0.215& 244.38& 44.4242 (37.91) & 44.4987 (41.23) & 0.168 &249.41& 42.5796 (4.99) & 45.8441 (42.25) & 7.667& 304.62\\
&11 & 45.4179 (35.84) & 45.5153 (35.49) & 0.215 &244.15& 44.4204 (35.11) & 44.4955 (38.05) & 0.169 &249.99& 42.5614 (3.50) & 45.8362 (39.36) & 7.694& 305.06\\
&12 & 47.9333 (32.19) & 48.0624 (35.95) & 0.269 &469.08& 46.9201 (31.72) & 47.0253 (40.26) & 0.224 &480.51 &42.5321 (3.60) & 48.2546 (49.45) & 13.455 &534.62\\
&13 & 47.8784 (31.37) & 48.0083 (31.35) & 0.271 &468.38& 46.8627 (55.10) & 46.9675 (60.91) & 0.224&480.22 & 42.4405 (3.11) & 48.1925 (53.38) & 13.553& 533.50\\

\midrule

\multirow{10}{*}{\rotatebox{90}{\textbf{States=150, Action=20}}}
&1  & 43.6925 (200.30) & 43.7633 (207.06) & 0.162 &249.85& 42.6896 (203.70) & 42.7386 (207.16) & 0.115 &255.76& 41.8469 (8.04) & 44.2428 (218.09) & 5.726 &325.35\\
&2  & 43.7764 (200.66) & 43.8488 (207.53) & 0.166 &249.81& 42.7444 (199.15) & 42.7939 (211.25) & 0.116 &256.16& 41.8901 (13.53) & 44.3142 (222.05) & 5.787& 326.00\\
&3  & 43.4614 (248.67) & 43.5302 (197.94) & 0.158 &263.75& 42.4757 (224.62) & 42.5225 (229.70) & 0.110 &269.99& 41.7760 (16.01) & 44.0622 (230.31) & 5.473 &339.84\\
&4  & 43.4946 (219.63) & 43.5639 (233.82) & 0.159 &264.52& 42.4884 (247.27) & 42.5351 (234.14) & 0.110 &270.85& 41.7781 (11.40) & 44.0639 (272.68) & 5.471& 339.83\\
&5  & 44.7857 (228.38) & 44.8902 (175.75) & 0.233 & 423.41&43.7940 (168.29) & 43.8775 (191.71) & 0.191 &434.02& 41.8038 (8.52) & 45.5204 (253.12) & 8.891 &503.65\\
&6  & 43.5498 (229.84) & 43.6195 (223.36) & 0.160 &263.73& 42.5487 (227.40) & 42.5955 (233.14) & 0.110 &270.32& 41.8351 (14.59) & 44.1211 (234.53) & 5.465& 340.57\\
&7  & 43.5508 (245.18) & 43.6211 (231.03) & 0.161 &263.93& 42.5170 (213.07) & 42.5641 (221.42) & 0.111 &270.16& 41.8522 (11.54) & 44.0919 (256.20) & 5.352 &340.61\\
&8  & 47.6036 (178.07) & 47.7279 (177.18) & 0.261 &867.56 &46.5762 (166.96) & 46.6759 (211.64) & 0.214 &888.66 &41.8229 (9.24) & 47.9296 (231.65) & 14.602 &958.01\\
&9  & 43.5265 (215.78) & 43.5955 (229.78) & 0.159 &263.75& 42.5180 (235.85) & 42.5649 (219.91) & 0.110 &270.14& 41.8689 (13.62) & 44.0818 (264.59) & 5.285 &340.24\\
&10 & 43.4362 (235.29) & 43.5051 (234.46) & 0.158 &278.21& 42.4164 (222.82) & 42.4627 (219.77) & 0.109 &285.10& 41.7363 (10.46) & 44.0076 (280.51) & 5.442&355.34 \\
&11 & 43.4976 (228.52) & 43.5664 (257.76) & 0.158 &277.81& 42.4858 (230.88) & 42.5319 (209.85) & 0.109 &284.7& 41.8273 (9.14) & 44.0542 (283.14) & 5.324& 355.1\\
&12 & 44.8369 (178.03) & 44.9437 (171.31) & 0.238 &716.01& 43.8050 (169.83) & 43.8902 (199.97) & 0.195 &733.31& 41.8144 (10.65) & 45.5839 (227.18) & 9.015 &800.96\\
&13 & 47.5367 (175.62) & 47.6579 (169.83) & 0.255 &714.13& 46.5291 (165.56) & 46.6263 (210.51) & 0.209 &732.66& 41.8370 (9.13) & 47.8728 (232.23) & 14.427&801.09 \\

\bottomrule

\end{tabular}

\begin{tablenotes}
\footnotesize

\item \textit{Note:}  Entries for Lower Bound and Upper Bound are reported as ``objective value (CPU time in seconds)''. The Gap$\%$ is the percentage gap given by the formula \ref{THGAP}. For each instance, all problem parameters are kept
fixed; only the vector $\gamma$ is varied across the three cases.
Lowe Bound and Upper Bound denote the optimal values of problems
\eqref{lob} and \eqref{eqn12}, respectively. ThGap(\%) is the percentage gap obtained using the extreme lower and upper bound from the table \ref{NMVMtable} and it gives bound on the Gap\%.

\end{tablenotes}

\end{threeparttable}
\end{minipage}%
}
\end{table}

\restoregeometry
\clearpage

\clearpage

\newgeometry{
    left=2.0 cm,
    right=2.0 cm,
    top=2.0cm,
    bottom=0.5cm
}

\begin{table}[p]
\centering
\rotatebox{90}{%
\begin{minipage}{0.97\textheight}
\centering
\caption{Performance of random CCMDPs under the NMVM distribution (Entries of $\Sigma^{1/2}$ are all non-negative)}
\label{tab:random_discounted_pos_sigma}

\scriptsize
\setlength{\tabcolsep}{2.5pt}
\renewcommand{\arraystretch}{1.25}

\begin{threeparttable}

\begin{tabular}{c|ccccc|ccccc|ccccc}
\toprule

& \multicolumn{5}{c|}{\textbf{$\gamma \geq \bm{0}$}}
& \multicolumn{5}{c|}{\textbf{$\gamma \leq \bm{0}$}}
& \multicolumn{5}{c}{\textbf{Mixed-sign $\gamma$}}
\\

\textbf{Instance}
& \textbf{LB1}
& \textbf{LB2}
& \textbf{UB}
& \textbf{Gap1}
& \textbf{Gap2}
& \textbf{LB1}
& \textbf{LB2}
& \textbf{UB}
& \textbf{Gap1}
& \textbf{Gap2}
& \textbf{LB1}
& \textbf{LB2}
& \textbf{UB}
& \textbf{Gap1}
& \textbf{Gap2}
\\

\midrule


\multicolumn{16}{c}{\textbf{States = 60, Actions = 10}}
\\[-1mm]
\midrule

1
& 46.7124 (2.86)
& 46.1660 (23.99)
& 46.8597 (2.87)
& 0.30
& 1.50
& 45.8814 (2.79)
& 45.2896 (25.39)
& 45.9794 (2.85)
& 0.21
& 1.52
& 44.2242 (0.83)
& 45.7407 (35.02)
& 46.8233 (2.00)
& 5.88
& 2.37
\\

2
& 46.6853 (2.72)
& 46.0865 (22.81)
& 46.8281 (2.84)
& 0.31
& 1.61
& 45.8305 (2.92)
& 45.2142 (25.17)
& 45.9250 (2.70)
& 0.21
& 1.57
& 43.8796 (0.74)
& 45.4343 (23.48)
& 46.5698 (1.91)
& 6.13
& 2.50
\\

3
& 46.6453 (3.07)
& 46.0784 (23.07)
& 46.7927 (2.97)
& 0.32
& 1.55
& 45.6720 (3.32)
& 45.0615 (22.97)
& 45.7669 (3.25)
& 0.21
& 1.57
& 44.3254 (0.74)
& 45.8614 (22.53)
& 46.9695 (1.77)
& 5.97
& 2.42
\\

4
& 47.0665 (3.46)
& 46.4821 (22.95)
& 47.2152 (3.34)
& 0.32
& 1.58
& 52.7057 (3.07)
& 52.0097 (22.72)
& 52.9888 (2.80)
& 0.54
& 1.88
& 44.1663 (0.77)
& 45.7435 (22.99)
& 46.8858 (1.90)
& 6.16
& 2.50
\\

5
& 46.6257 (3.10)
& 46.0502 (23.12)
& 46.7720 (3.47)
& 0.31
& 1.57
& 52.6162 (3.18)
& 51.9124 (22.65)
& 52.8959 (3.07)
& 0.53
& 1.89
& 44.3121 (0.79)
& 45.8447 (22.95)
& 46.9557 (1.96)
& 5.97
& 2.42
\\
6&48.3194(3.62)&48.2289(23.79)&48.4966(3.56)&0.36&0.56&47.3050(3.57)&47.1968(22.37)&47.4601(3.56)&0.36&0.55&44.2275(0.73)&47.6695(22.52)&48.8740(1.69)&10.50&2.52\\
7&48.3401(3.64)&48.2477(22.59)&48.5190(3.72)&0.37&0.56&47.3069(3.76)&47.1974(23.58)&47.4634(3.81)&0.33&0.56&44.6086(0.68)&47.312(22.55)&48.4864(1.87)&8.69&2.48\\
8&45.5467(3.62)&45.5009(22.79)&45.6488(3.57)&0.22&0.32&44.5356(2.71)&44.4751(22.71)&44.6143(3.64)&0.17&0.31&44.1554(0.69)&44.9225(22.69)&45.9451(1.62)&4.05&2.27\\
9&45.8078(2.58)&45.7582(22.56)&45.9126(3.59)&0.22&0.33&44.7632(2.60)&44.6987(22.62)&44.8458(3.67)&0.18&0.32&44.3915(0.67)&45.1791(22.69)&46.2213(1.58)&4.12&2.30\\
10&49.8651(2.60)&49.7466(22.27)&50.0880(3.62)&0.44&0.68&48.8224(3.62)&48.6893(22.53)&49.0215(2.84)&0.40&0.68&44.1309(0.68)&49.1633(22.45)&50.5109(1.87)&14.45&2.74\\

\midrule

\multicolumn{16}{c}{\textbf{States = 120, Actions = 15 }}
\\[-1mm]
\midrule
1&49.6076(60.84)&48.8917(50.66)&49.8472(55.10)&0.48&1.95
& 44.9544 (66.27)
& 44.3428 (42.36)
& 45.0420 (57.83)
& 0.19
& 1.58
&42.3086(4.12)&42.4972(42.04)&44.7589(26.70)&5.79&5.32\\
2& 44.9228 (62.93)
& 44.3238 (39.10)
& 45.0089 (60.40)
& 0.19
& 1.55
& 45.0397 (67.41)
& 44.4469 (41.17)
& 45.1260 (57.57)
& 0.19
& 1.53
&42.3457(4.25)&43.6254(38.95)&44.8405(27.30)&5.89&2.79\\
3& 48.1410 (61.39)
& 47.5109 (38.16)
& 48.3121 (61.37)
& 0.36
& 1.69
& 44.9933 (67.52)
& 44.3768 (40.94)
& 45.0811 (58.25)
& 0.20
& 1.59
&42.3394(4.18)&42.4690(44.44)&44.7068(26.49)&8.30&5.27\\
4&191.0048(62.01)&186.7386(42.71)&194.6937(60.10)&1.93&4.26
&189.8741(59.90)&185.5931(39.83)&193.5281(59.12)&1.92&4.28
&42.3591(4.12)&48.7356(35.61)&51.5823(34.84)&21.77&5.84\\
5& 52.7892 (62.67)
& 52.0327 (40.51)
& 53.0410 (64.30)
& 0.55
& 2.01
& 47.0830 (64.84)
& 46.6164 (41.02)
& 47.2238 (57.70)
& 0.30
& 1.74
&42.3072(4.22)&42.4416(40.81)&44.7065(25.92)&8.35&5.34\\
6&117.1340(68.75)&114.6724(38.29)&119.0527(65.13)&1.64&3.82&54.3753(63.11)&53.4477(35.59)&54.7024(64.24)&0.60&2.35&42.3466(4.17)&44.7249(38.81)&47.2679(33.37)&11.6&5.69\\
7&55.2679(64.40)&54.3940(36.13)&55.6445(66.12)&0.68&2.30& 45.8095(64.03)&45.1359(39.90)&45.9270(60.39)&0.26&1.75&42.3515(4.29)&44.5398(38.42)&45.8835(29.82)&8.34&3.02\\
8&46.8430(56.68)&46.2004(41.40)&47.0124(64.03)&0.36&1.76&45.8875(60.51)&45.2263(39.89)&46.0065(64.74)&0.26&1.73 &42.3167(4.32)&42.5718(40.32)&44.8285(27.15)&5.94&5.30\\
9&44.9333 (61.22)
& 44.3243 (41.51)
& 45.0817 (60.13)
& 0.19
& 1.57&45.8806(64.87)&45.2254(38.48)&45.9973(63.86)&0.25&1.71&42.3129(4.20)&43.5552(43.29)&44.7514(27.55)&5.76&2.75\\
10& 52.7477 (60.57)
& 52.0104 (42.03)
& 53.0410 (60.49)
& 0.56
& 1.98& 47.0199 (67.61)
& 46.3483 (40.80)
& 47.1627 (58.53)
& 0.30
& 1.76&42.3444(4.20)&42.5920(45.31)&44.8415(27.19)&5.90&5.28\\

\midrule
\multicolumn{16}{c}{\textbf{States = 150, Actions = 20}}
\\[-1mm]
\midrule
1&46.5131(156.88)&46.3398(222.8404)&46.6647(171.28)&0.33&0.701&45.51(172.51)&45.32(216.23)&45.6385(192.91)&0.28&0.702&41.8363(8.72)&45.8072(234.54)&47.3779(214.15)&13.24&3.42\\
2&46.4382(211.45)&46.2670(222.85)&46.5900(170.71)&0.326&0.698&45.4468(157.05)&45.2625(204.20)&45.5770(191.49)&0.286&0.694&41.7497(12.66)&45.7399(220.59)&47.3027(217.22)&13.30&3.41\\
3&46.4529(165.93)&46.2838(233.57)&46.6017(166.51)&0.320&0.686&45.4696(172.40)&45.2843(224.96)&45.5983(201.32)&0.283&0.693&41.8363(168.09)&45.8072(234.54)&47.3779(189.03)&13.246&3.429
\\
4&44.8397(162.69)&44.7278(248.27)&44.9460(161.60)&0.237&0.487&43.8136(169.81)&43.6884(244.52)&43.8980(193.35)&0.192&0.481&41.7939(10.83)&44.1593(244.52)&45.5853(236.62)&9.07&3.22\\
5&44.8783(162.08)&44.7656(268.78)&44.9853(164.47)&0.238&0.490&43.8378(168.30)&43.7118(240.21)&43.9223(190.16)&0.192&0.481&41.8343(12.86)&44.1845(268.51)&45.5867(231.13)&8.97&3.17\\
6&52.0006(189.49)&51.6476(242.27)&52.2884(191.11)&0.553&1.240&51.0070(197.99)&50.6410(243.22)&51.2746(231.68)&0.524&1.251&41.8706(11.19)&51.1513(251.54)&53.1601(216.78)&26.962&3.927\\
7&50.0841(217.37)&49.7884(230.02)&50.3286(218.42)&0.488&1.085&49.0915(206.10)&48.7762(232.83)&49.3151(233.45)&0.455&1.104&41.8310(8.97)&49.2822(238.14)&51.1741(212.40)&22.335&3.838\\
8&43.5937(190.65)&43.5319(290.10)&43.6633(204.01)&0.159&0.301&42.5656(206.23)&42.4891(282.63)&42.6124(195.72)&0.110&0.290&41.8726(9.01)&42.94(293.46)&44.1689(218.81)&5.484&2.849\\
9&43.5264(199.39)&43.4656(287.22)&43.5938(200.15)&0.154&0.295&42.5281(189.03)&42.4522(286.82)&42.5742(188.20)&0.108&0.287&41.8435(11.45)&42.9188(292.19)&44.1332(200.61)&5.472&2.829\\
10&43.4203(192.84)&43.3580(285.87)&43.4890(196.62)&0.158&0.302&42.4135(187.54)&42.3375(278.93)&42.4600(188.86)&0.109&0.289&41.7611(8.87)&42.7917(276.30)&43.9862(218.37)&5.328&2.791\\
11&43.4724(199.73)&43.4125(281.48)&43.5399(192.14)&0.155&0.293&42.4473(197.47)&42.3730(281.42)&42.4926(191.35)&0.106&0.282&41.8138(9.78)&42.8441(280.17)&44.0258(236.89)&5.290&2.758\\
\bottomrule

\end{tabular}

\begin{tablenotes}
\footnotesize

\item \textit{Note:} Entries for LB1, LB2, and UB are reported as
``objective value (CPU time in seconds)''. Gap1 and Gap2 are reported
as percentage gap corresponding to LB1, LB2, respectively. For each instance, all problem parameters are kept
fixed; only the vector $\gamma$ is varied across the three cases.
LB1, LB2, and UB denote the optimal values of problems
\eqref{lob}, \eqref{TAthm}, and \eqref{eqn12}, respectively.

\end{tablenotes}

\end{threeparttable}
\end{minipage}%
}
\end{table}

\restoregeometry
\clearpage

\subsection{Comparison between the general approximation in \cite{varagapriya2025convex} and proposed approximations}\label{gen_app_comp}
\begin{wrapfigure}{r}{0.50\textwidth}
\centering
 \includegraphics[width=\linewidth]{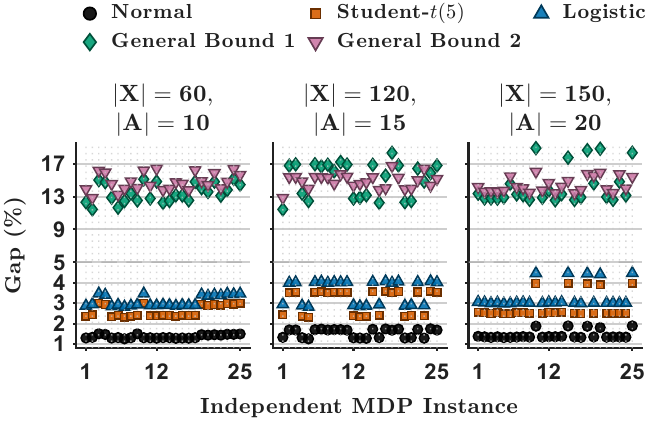}
    \caption{\footnotesize In the figure `\textcolor{cBound2}{$\blacktriangledown$}
' and `\textcolor{cBound1}{$\blacklozenge$}
' indicate the percentage gaps corresponding to the general upper bounds in Part 1 of Theorem 3.5 and Theorem 3.7 of \cite{varagapriya2025convex}, respectively, with the common lower bound from Theorem 3.9 of \cite{varagapriya2025convex}. Also, `\textcolor{cLogistic}{$\blacktriangle$}', `\textcolor{cStudent}{$\blacksquare$}', and `\textcolor{cNormal}{$\bullet$}' denote the percentage gaps for the upper- and lower-bound approximations \eqref{MMDP3} and \eqref{MMDP4} of the mixture of Logistic, mixture of Student-$t$(5), and mixture of Normal distributions, respectively. Note that the vertical axis is stretched in the $1$--$5\%$ gap region to clearly distinguish the different mixture distribution approximations. }
\label{fig:-com_gap}
\end{wrapfigure}

\VS{The recent work \cite{varagapriya2025convex} develops general convex approximations for joint CCMDPs when the underlying probability distribution is unknown. In particular, these approximations are derived using standard probability inequalities and require partial distributional information about the uncertain parameters, such as their means and covariance matrices, or their means and upper and lower bounds. The authors further demonstrate empirically that, when the underlying probability distributions are known, approximations specifically tailored to those distributions, as proposed in \cite{Varagpriya2023}, yield better performance than the general convex approximations developed in \cite{varagapriya2025convex}. A similar pattern is observed with our proposed approximations for mixture distributions, as illustrated in \mbox{Figure \ref{fig:-com_gap}}.}

Following the procedure in Section \ref{Garnet}, we randomly generate MDP instances and the mean vectors $\mu_i,\ i=1,2,3$ and covariance matrices $\Sigma_i,i=1,2,3$ for each instance and use the same mixture weight vector $\bm{\pi}$. We consider three types of finite mixture distributions separately: a mixture of three normal distributions, a mixture of three logistic distributions, and a mixture of three Student-$t$(5) distributions. In all cases, the components have the same randomly generated  $\mu_i$ and $\Sigma_i$ \VS{as location and scale parameters, respectively.} For all three types of distributions, we solve the proposed upper and lower bound approximations \eqref{MMDP3} and \eqref{MMDP4}, respectively. 

\VS{For the comparison, we consider upper bound approximations given in part 1 of Theorem 3.5 and Theorem 3.7 and the lower bound approximation given in Theorem 3.9 of \cite{varagapriya2025convex}. These approximations use only the mean and covariance matrix of the random vector or its mean, upper and lower bounds, as required by the respective theorems. We take the mean and covariance matrix of the corresponding mixture distribution, given by $\sum\limits_{i=1}^{3}\pi_i \mu_i$ and $\sum\limits_{i=1}^{3}\pi_i \Sigma_i + \sum\limits_{i=1}^{3} \pi_i \mu_i \mu_i^\top-\Bigg(\sum\limits_{i=1}^{3}\pi_i \mu_i \Bigg)\Bigg(\sum\limits_{i=1}^{3}\pi_i \mu_i \Bigg)^\top$.
We use  the same procedure for computing upper and lower bounds of the cost vector as in Section 5.1 of \cite{varagapriya2025convex} and fix the other parameters values same as given in \cite{varagapriya2025convex}. Notably, these assumptions do not alter the model presented in this article. We  evaluate the general approximations and report a numerical comparison in Figure \ref{fig:-com_gap}, which presents the percentage gaps obtained across 25 MDP instances.}
 The results indicate that the proposed upper and lower bound approximations \eqref{MMDP3}, \eqref{MMDP4} provide tighter bounds than the general approximations given in \cite{varagapriya2025convex} for all three types of mixture distributions.
\section{Conclusion}\label{conclusion}
\VS{We study CCMDPs with known transition probabilities and random costs following mixture distributions. In particular, we consider mixtures of elliptical distributions and normal-mean-variance mixture distributions. For each setting, we develop convex approximations that provide upper and lower bounds on the optimal cost of the CCMDP. In the case of mixtures of elliptical distributions, these approximations involve quantile functions that are not directly amenable to standard convex solvers. To address this computational challenge, we further approximate the resulting bounds using sequence of linear programs (LPs) and establish their asymptotic convergence.} We assess the gap between the bounds obtained from the approximations in both settings through extensive numerical experiments on randomly generated instances of a fisheries management problem and on the widely used Garnet class of benchmark MDPs.

  \section*{Declarations}
   \textbf{Fundings : }The first author's research was supported by CSIR, India.
The research of the second and third authors was supported by CEFIPRA Project No. 72T28-1. The third author was also partially supported by the French government under the France 2030 program, reference ANR-11-IDEX-0003 within the OI H-Code.\\ \\
\textbf{Conflict of interest : }The authors declare that they have no conflict of interest.\\ \\
\textbf{Data availability : }The synthetic MDP instances used in our numerical experiments were generated using the standard benchmark framework, namely Garnet which is described in section \ref{Garnet}. No external datasets were analyzed in this study.

\bibliographystyle{spmpsci}       
\bibliography{References}
\end{document}